\documentclass[11pt,a4paper]{article}
\usepackage[margin=1in]{geometry}
\usepackage[T1]{fontenc}
\usepackage{lmodern}
\usepackage{xcolor}
\usepackage{amsmath,amssymb,amsthm,mathtools}
\usepackage{enumitem}
\usepackage{aliascnt}
\usepackage{cite}
\usepackage[hidelinks]{hyperref}
\usepackage[nameinlink,capitalize]{cleveref}
\usepackage{fancyhdr}
\newtheorem{theorem}{Theorem}[section]
\newaliascnt{proposition}{theorem}
\newtheorem{proposition}[proposition]{Proposition}
\aliascntresetthe{proposition}
\newaliascnt{lemma}{theorem}
\newtheorem{lemma}[lemma]{Lemma}
\aliascntresetthe{lemma}
\newaliascnt{corollary}{theorem}
\newtheorem{corollary}[corollary]{Corollary}
\aliascntresetthe{corollary}
\numberwithin{equation}{section}
\theoremstyle{remark}
\newaliascnt{remark}{theorem}

\aliascntresetthe{remark}
\newcommand{\T}{\mathbb T}
\newcommand{\E}{\mathbb E}
\newcommand{\PP}{\mathbb P}
\newcommand{\R}{\mathbb R}

\newcommand{\Cov}{\operatorname{Cov}}
\newcommand{\dist}{\operatorname{dist}}
\newcommand{\one}{\mathbf 1}
\newcommand{\dd}{\mathrm d}
\newcommand{\MM}{\mathrm{MM}}

\newcommand{\good}{\mathrm{good}}
\newcommand{\bad}{\mathrm{bad}}
\newcommand{\Pois}{\operatorname{Pois}}
\newcommand{\PPP}{\operatorname{PPP}}
\newcommand{\conf}{\mathrm{conf}}
\newcommand{\Simple}{\mathsf{Simple}}

\title{Extremes of the zero-average membrane model on random regular graphs}
\author{
Alessandra Cipriani\thanks{Department of Statistical Science, University College London, United Kingdom. Email:~\href{mailto:a.cipriani@ucl.ac.uk}{~\texttt{a.cipriani@ucl.ac.uk}}}
\and
Lisa Hartung\thanks{Institute of Mathematics, Johannes Gutenberg University Mainz, Germany \& RMU Co-Affiliate of Technical University Darmstadt, Germany. Email: \href{mailto:lhartung@uni-mainz.de}{\texttt{lhartung@uni-mainz.de}}}
\and
Rajat Subhra Hazra\thanks{Mathematical Institute, Leiden University, The Netherlands. Email: \href{mailto:r.s.hazra@math.leidenuniv.nl}{\texttt{r.s.hazra@math.leidenuniv.nl}}}
\and
Andreas Klippel\thanks{Institute of Mathematics, Johannes Gutenberg University Mainz, Germany. Email: \href{mailto:anklippe@uni-mainz.de}{\texttt{anklippe@uni-mainz.de}}}
}
\date{}

\begin{document}
\maketitle

\begin{abstract}
The article studies the zero-average membrane model on random regular graphs of fixed
degree $r\geq3$ and proves that the
rescaled extremal point process and  its maximum converge jointly to a Poisson
point process on the line with intensity $\mathrm{e}^{-t}\dd t$ and its largest atom.
The same conclusion holds for every diverging sequence of degrees,
including the complete graph. The normalisation is determined by the
variance of the membrane model on the infinite regular tree. Without this
variance correction, a shift appears when the degree is of order $\log N$.
Our proofs combine Gaussian comparison with local heat-kernel estimates
and covariance bounds uniform in the degree.
\end{abstract}

\noindent\textbf{Keywords:} extreme value theory, membrane model, Gumbel limit,
random regular graph.

\section{Introduction}\label{sec:introduction}
{The membrane, or bilaplacian, model is a Gaussian random interface that models surfaces penalised for bending.
At each site, the penalty is the squared difference between the height
there and the average height of its neighbours, a discrete measure of
curvature known as the discrete Laplacian.} {The membrane model has been mostly studied on the Euclidean lattice and there is little known for the same model on other types of graphs}. For the membrane model on $\mathbb Z^d$, $d\geq5$, Chiarini,
Cipriani and Hazra \cite{CCHInterfaces} proved Gumbel fluctuations of the
maximum and Poisson convergence of the spatially marked extremal process,
both in infinite volume and with zero boundary conditions outside growing
boxes. {The Stein--Chen argument in \cite{CCHInterfaces} also applies to other Gaussian interfaces in the supercritical regime, like the Gaussian free field on $\mathbb Z^d$ in dimension at least three~\cite{CCHProcess,CCHGFF}.} The picture changes in dimension four, where the membrane model is logarithmically correlated. {Extremes of log-correlated Gaussian fields have been studied
intensively. The basic example is the two-dimensional discrete Gaussian
free field, for which the convergence of the maximum, as well as the convergence of the full extremal process, is now well-understood~\cite{BDG,BZ,BDZ,BL1,BL2}. Extensions are present in Madaule \cite{Madaule}
which proved convergence of the maximum for star-scale invariant fields, and in
Ding, Roy and Zeitouni \cite{DRZ}, which proved convergence of the centred
maximum for a general class of log-correlated Gaussian fields. In both
cases the limit is a randomly shifted Gumbel law.}

{For the membrane model in $d=4$, Kurt \cite{Kurt} found the leading
order of the maximum, and Cipriani \cite{CiprianiHigh} determined the
dimension of the set of high points.} Schweiger
\cite{Schweiger} proved convergence of the centred maximum to a randomly
shifted Gumbel law, {using the criterion of \cite{DRZ}. Ge, Li and
Zhao \cite{GLZ} recently studied the extremal process}.
{In dimensions
$d=2,3$, Cipriani, Dan and Hazra \cite{CDHScaling} obtained the limit
of the rescaled maximum from convergence of the rescaled field to the
continuous membrane model. The limiting random variable is the
supremum of the continuum field.}

{We consider a zero-average version of the membrane model and study its largest heights on a random regular graph. Works on this interface beyond $\mathbb{Z}^d$ include} regular trees, where Cipriani, Dan, Hazra and Ray \cite{CDHRR} constructed
the infinite-volume membrane model and computed its covariance explicitly.
They proved a Gumbel limit for the maximum of this field restricted to
growing balls, for every degree $r\geq3$. For the finite-volume model
with zero boundary conditions, their Gumbel theorem uses individual
variance normalisation and assumes $r\geq14$. Their analysis uses
Vanderbei's probabilistic representation of discrete biharmonic Dirichlet
problems \cite{Vanderbei}. {In comparison to \cite{CDHRR}, here we are using an alternative definition of the model}, a zero-average version defined on an entire regular graph, with a
global zero-sum constraint in place of an external boundary condition.
Its local covariance is described by the infinite-tree
kernel from \cite{CDHRR}.

{Other random interfaces have received equal interest. We have already mentioned the discrete Gaussian free field in the supercritical regime. Besides,}
Das and Hazra \cite{DH} used a coupling with the infinite-volume field to prove that, on the discrete torus in dimension \(d\geq 3\), the extremal point process of the zero-average Gaussian free field converges to a Poisson random measure. As a consequence, the centered and scaled maximum converges in distribution to the standard Gumbel law. Hartung, Klippel and M\"onch
\cite{HKM} proved joint convergence of the extremal process and maximum of the zero-average Gaussian
free field on random regular graphs 
by combining a Gaussian comparison principle with Green-function
estimates.

Finally, let us mention that the zero-average Gaussian free field is also the model considered for level-set percolation on locally tree-like expanders by Ab\"acherli and
\v{C}ern\'y \cite{AC}, who established a phase transition in the sizes of connected components.
For random regular graphs, Conchon-Kerjan \cite{ConchonKerjan} proved that a unique giant component emerges in the supercritical regime and described its geometry. 


\subsection{Model and main results}\label{sec:model}

Let $G=(V,E)$ be a finite connected simple $r$-regular graph with
$r\geq3$ and $|V|=N$. We write $P_G$ for the transition matrix of
simple random walk and $L_G=I-P_G$ for the normalised graph Laplacian.
The zero-average subspace is
\[
 H_0(V)=\left\{f:V\to\R:\sum_{x\in V}f(x)=0\right\}.
\]
The zero-average membrane model on $G$ is the centred Gaussian field
$\varphi=(\varphi_x)_{x\in V}$ with covariance
\begin{equation}\label{eq:membrane-covariance}
 M_G(x,y)=\Cov_G^{\MM}(\varphi_x,\varphi_y)
         =(L_G|_{H_0(V)})^{-2}(x,y).
\end{equation}
Inverses on $H_0(V)$ are extended by zero on constant functions.
In particular, $\sum_x\varphi_x=0$ almost surely. We denote the law
of the field by $\PP_G^{\MM}$.

For the first result, $r\geq3$ is fixed and $G_N=(V_N,E_N)$ is uniform
among the simple $r$-regular graphs on $V_N=[N]$, with $Nr$ even.
Its law is denoted by $\PP$, and the annealed field law is
\[
 \PP_N^{\MM}=\int\PP_G^{\MM}\,\dd\PP(G).
\]
On disconnected graphs we set the field equal to zero. Their probability
tends to zero by \cref{prop:rrg-high-probability-event,lem:gd-gap}.

We use the Gaussian extreme-value levels
\begin{equation}\label{eq:rrg-levels}
 a_N=\sqrt{2\log N}
       -\frac{\log\log N+\log(4\pi)}{2\sqrt{2\log N}},
 \qquad b_N=a_N^{-1},
\end{equation}
and the variance
\begin{equation}\label{eq:rrg-sigma}
 \sigma_{r,\MM}^2
       =\frac{(r-1)((r-1)^2+1)}{(r-2)^3}
\end{equation}
of the membrane model on the infinite $r$-regular tree; see
\cite{CDHRR} and \cref{lem:tree-covariance} below.
For the field $\varphi^{(N)}$ on $G_N$, the associated extremal process
and maximum are
\[
 \eta_N=\sum_{x\in V_N}
       \delta_{(\varphi_x^{(N)}/\sigma_{r,\MM}-a_N)/b_N},
 \qquad
 H_N=\frac{\max_{x\in V_N}\varphi_x^{(N)}/\sigma_{r,\MM}-a_N}{b_N}.
\]
Let $\eta$ be a Poisson point process on $\R$ with intensity $\mathrm{e}^{-t}\dd t$,
and write $H=\sup\operatorname{supp}\eta$ for its largest atom.
We denote the law of this process by $\PPP(\mathrm{e}^{-t}\dd t)$ and use the
vague topology for point-process convergence.

The sets $\Omega_N$ in \eqref{eq:rrg-good-event} consist of connected
simple $r$-regular graphs with a uniform spectral gap and a bound on
the number of vertices whose neighbourhood is not tree-like.

\begin{theorem}[Membrane extremes at fixed degree]\label{thm:rrg-extremes}
The sets $\Omega_N$ from \eqref{eq:rrg-good-event} have the property that
$\lim_{N\to\infty }{\PP(G_N\in\Omega_N)=1}$
and, for every deterministic sequence of graph realisations
$G_N\in\Omega_N$, under $\PP_{G_N}^{\MM}$,
\begin{equation}\label{eq:rrg-joint-limit}
    (\eta_N,H_N)\Longrightarrow(\eta,H)
\end{equation}
as $N\to \infty$, where $\Longrightarrow$ denotes convergence in law. In particular,
\begin{equation}\label{eq:rrg-point-process-limit}
    \sum_{x\in V_N}
    \delta_{\left(\varphi_x^{(N)}/\sigma_{r,\MM}-a_N\right)/b_N}
    \Rightarrow
    \PPP(\mathrm{e}^{-t}\dd t).
\end{equation}
Consequently, for every $t\in\R$,
\begin{equation}\label{eq:rrg-gumbel-limit}
    \lim_{N\to \infty}\PP_{G_N}^{\MM}\left(
        \max_{x\in V_N}\varphi_x^{(N)}
        \leq
        \sigma_{r,\MM}(a_N+t b_N)
    \right)
    =
    \exp(-\mathrm{e}^{-t}).
\end{equation}
The same joint convergence and maximum distribution hold annealed, that
is, under $\PP_N^{\MM}$.
\end{theorem}

For growing degrees as $N\to \infty$, let $G_N$ be uniform
among the simple $r_N$-regular graphs on $V_N=[N]$, where
\begin{equation}\label{eq:gd-admissible}
    3\leq r_N\leq N-1,\qquad Nr_N\in2\mathbb N,
    \qquad r_N\longrightarrow\infty.
\end{equation}
Put
\begin{equation}\label{eq:gd-tree-variance}
    \sigma_N^2=\sigma_{r_N,\MM}^2
       =\frac{(r_N-1)((r_N-1)^2+1)}{(r_N-2)^3},
\end{equation}
and use the same $\eta_N,H_N$ with $\sigma_N$ in place of
$\sigma_{r,\MM}$. The graph and annealed laws, and the convention on
disconnected graphs, are defined in the same way. In this regime,
$\Omega_N$ denotes a set of connected simple $r_N$-regular graphs
on $V_N$; these sets are constructed in Section~\ref{sec:gd}.

\begin{theorem}[Membrane extremes at growing degree]\label{thm:gd-main}
Under \eqref{eq:gd-admissible}, the sets $\Omega_N$ from
\eqref{eq:gd-good-event} satisfy
$\lim_{N\to\infty}\PP(G_N\in\Omega_N)=1$ and, for every deterministic sequence
$G_N\in\Omega_N$, under $\PP_{G_N}^{\MM}$,
\begin{equation*}
    (\eta_N,H_N)\Longrightarrow(\eta,H).
\end{equation*}
as $N\to \infty$. In particular, for every $t\in\R$,
\[
    \lim_{N\to\infty}\PP_{G_N}^{\MM}\!\left(
       \max_x\varphi_x^{(N)}\leq\sigma_N(a_N+t b_N)\right)
       =\exp(-\mathrm{e}^{-t}).
\]
The same conclusions hold annealed.
\end{theorem}


Put
\[
    \widetilde\eta_N=\sum_{x\in V_N}\delta_{(\varphi_x^{(N)}-a_N)/b_N},
    \qquad
    \widetilde H_N=\frac{\max_x\varphi_x^{(N)}-a_N}{b_N},
\]
and let $\tau_c\eta$ denote translation of $\eta$ by $c\in\R$.
For $\theta\in[0,\infty]$, assume
\begin{equation}\label{eq:gd-transition-assumption}
\lim_{N\to\infty} \log N/r_N=\theta.
\end{equation}

\begin{corollary}\label{cor:gd-transition}
Under \eqref{eq:gd-admissible} and \eqref{eq:gd-transition-assumption},
if $\theta<\infty$, then, quenched and annealed as in \cref{thm:gd-main}, for $N\to\infty$,
\[
    (\widetilde\eta_N,\widetilde H_N)
       \Longrightarrow(\tau_{3\theta}\eta,H+3\theta),
\]
with limiting intensity $\mathrm{e}^{3\theta}\mathrm{e}^{-t}\dd t$.
If $\theta=\infty$, then
$\widetilde H_N/(\log N/r_N)\to3$ in probability.
\end{corollary}
{Let us explain heuristically why the tree variance determines the right
normalisation for the extremes, both at fixed degree and when the degree grows with the size of the graph. One expects the extremes of a Gaussian field on $N$ sites
to behave like those of $N$ independent Gaussian variables with the same
variances. Most vertices have a tree-like neighbourhood of radius
of order $\log N$. Recalling $\sigma_{r,\MM}^2$ in \eqref{eq:rrg-sigma}, at
such vertices the variance equals
$\sigma_{r,\MM}^2$ up to a polynomially small error, and the remaining
vertices are too few to carry extremes. For growing degree $r_N$, the variance is
$\sigma_{r_N,\MM}^2=1+3/r_N+O(r_N^{-2})$. Omitting the latter factor therefore
shifts the maximum by about $3\log N/r_N$, which is of order one when $r_N$
is of order $\log N$.
}

\paragraph*{Outline of the proofs and main contribution}
{The main contribution of this article is an extension of the
extreme-value analysis of the zero-average Gaussian free field on random
regular graphs in \cite{HKM} to the membrane model, at fixed degree and for
every diverging degree sequence. We identify the variance $\sigma_{r,\MM}^2$
of the membrane model on the infinite tree as the normalisation, and we show
that omitting it produces the shift in \cref{cor:gd-transition}. The main
technical input consists of covariance estimates for the inverse square of
the graph Laplacian, which are uniform in the degree where this is needed.

The scheme of the proofs is the following. We standardise the field at each vertex
and compare it with independent standard Gaussian variables, using the
comparison principle of \cite{HKM}. In the form of \cref{thm:comparison},
this requires two properties of the correlations: they are bounded away
from one, and the weighted sum $T_N$ in \eqref{eq:comparison-criterion}
tends to zero. We then replace the individual standard deviations by the
common constant, namely $\sigma_{r,\MM}$ for fixed degree and
$\sigma_N=\sigma_{r_N,\MM}$ for growing degree. 
The covariance estimates are based
on the heat-kernel representation \eqref{eq:finite-membrane-heat}. In
contrast to the Green function of the Gaussian free field, the integrand
contains an additional factor $t$, so that the covariance depends more
strongly on the behaviour of the walk at large times.

At fixed degree, most vertices have a neighbourhood of radius of order
$\log N$ that is a tree. Started from such a vertex, the random walk cannot
tell the graph apart from the infinite $r$-regular tree up to times of
order $\log N$. At later times, the spectral gap of the graph makes the
contribution small. Hence the covariance agrees with that of the membrane
model on the tree up to a polynomially small error
(\cref{lem:local-approximation}). It is also polynomially small for
vertices at distance larger than a small multiple of $\log N$
(\cref{lem:far-pair}). A union bound shows that the vertices without a
tree-like neighbourhood are too few to carry extreme values
(\cref{lem:bad-vertices}). For the random regular graph, the spectral gap
holds with high probability by \cite{Friedman}, and the number of vertices
without a tree-like neighbourhood is controlled by an exploration argument
from \cite{HKM}.

For diverging degrees, all correlations tend to zero. We show that the
entries of the covariance matrix $M_{G_N}$ from
\eqref{eq:membrane-covariance} differ from those of the identity matrix by
at most $C/r_N$, and that
$\sum_{x,y}|M_{G_N}(x,y)|\leq CN(\log N)^2$ (\cref{lem:gd-covariance}).
The constant $C$ depends only on the spectral gap, which is bounded below
with high probability for all degrees (\cref{lem:gd-gap}). These two bounds
suffice for \cref{thm:comparison}. To pass to the common normalisation
$\sigma_N$, the bound $C/r_N$ is enough when $r_N>(\log N)^2$. For smaller
degrees, we use the tree approximation of the variance at radius of order
$\log\log N$ (\cref{lem:gd-local-count}).}
\paragraph*{Structure of the paper}Section~\ref{sec:comparison} states the Gaussian comparison principle
of \cite{HKM} and derives a criterion in terms of the correlations.
Section~\ref{sec:covariance} proves the covariance estimates.
Section~\ref{sec:fixed} proves \cref{thm:rrg-extremes}, and
Section~\ref{sec:gd} proves \cref{thm:gd-main},~\cref{cor:gd-transition}
and treats the complete graph.

\paragraph*{Notation}Throughout, the positive constants denoted by $C,c$ may change from
line to line; their allowed parameter dependence is stated locally. {We also employ the standard Landau notation $o(\cdot)$ and $O(\cdot)$ with respect to the parameter $N$ growing to infinity. Similarly, $\longrightarrow$ and $\Longrightarrow$ hold as convergence symbols, as real numbers resp. in distribution, for $N\to\infty$.}
\paragraph*{Statement on AI usage} During the preparation of this work, the authors used Fable 5.2 and Opus 5.5 to improve grammar and readability. the mathematical content is entirely human generated. After using this tool, the authors reviewed and edited the content as needed and take full responsibility for the final manuscript.
\paragraph*{Acknowledgements} AC is supported by the EPSRC New Investigator Grant
UKRI3308. This work was initiated at the International Centre for Theoretical Sciences (ICTS) during the program ICTS-Networks workshop ``Challenges in Networks'' 2026 (Code: ICTS/NETWORKS2026/04).
\section{Gaussian comparison}\label{sec:comparison}

This section provides the Gaussian input for the proofs of
\cref{thm:rrg-extremes,thm:gd-main}. We recall the comparison principle
of \cite{HKM} in the Poisson case (\cref{lem:general-comparison}) and a
bound on bivariate Gaussian window probabilities
(\cref{lem:bivariate-window}), and combine them into a criterion that
involves only the pairwise correlations of the field
(\cref{thm:comparison}).

Throughout this section, $I_N$ is a finite index set with $m_N=|I_N|$,
the levels $a_N,b_N$ are given by \eqref{eq:rrg-levels}, and $(\eta,H)$
is the Poisson point process with intensity $\mathrm{e}^{-t}\dd t$ and its largest
atom from \cref{sec:introduction}.

Let $X_N(0)=(X_{N,i}(0))_{i\in I_N}$ and $X_N(1)=(X_{N,i}(1))_{i\in I_N}$
be independent centred Gaussian vectors. For $0\leq h\leq1$, their
interpolation and its covariance matrix are
\[
 X_N(h)=\sqrt{1-h}\,X_N(0)+\sqrt h\,X_N(1),\qquad
 \Sigma_N(h)=\Cov(X_N(h))=(1-h)\Sigma_N(0)+h\Sigma_N(1),
\]
and the associated extremal process and maximum are
\[
 \mathcal Q_N(h)=\sum_{i\in I_N}\delta_{(X_{N,i}(h)-a_N)/b_N},
 \qquad
 Q_N(h)=\max_{i\in I_N}\frac{X_{N,i}(h)-a_N}{b_N}.
\]
For a bounded open set $S\subset\R$, define the comparison error
\begin{equation}\label{eq:general-comparison-error}
 \mathcal C_N(S):=\frac1{b_N^2}\int_0^1
   \sum_{\substack{i,j\in I_N\\i\ne j}}
     |\Sigma_{N,ij}(1)-\Sigma_{N,ij}(0)|\,
 \PP\bigl(X_{N,i}(h)\in a_N+b_NS,\ X_{N,j}(h)\in a_N+b_NS\bigr)\dd h.
\end{equation}

\begin{lemma}[{\cite[Theorem~2.1]{HKM}}]\label{lem:general-comparison}
Assume that
\begin{equation}\label{eq:comparison-diagonal}
 \Sigma_{N,ii}(0)=\Sigma_{N,ii}(1)>0,\qquad i\in I_N,
\end{equation}
and that
\begin{equation*}
 (\mathcal Q_N(0),Q_N(0))\Longrightarrow(\eta,H),
 \qquad \mathcal C_N(S)\longrightarrow0
 \quad\text{for every bounded open set }S\subset\R.
\end{equation*}
Then
\[
 (\mathcal Q_N(1),Q_N(1))\Longrightarrow(\eta,H).
\]
\end{lemma}

\begin{lemma}[{\cite[Lemma~2.5]{HKM}}]\label{lem:bivariate-window}
Let $(U,V)$ be a centred Gaussian vector with unit variances and
correlation $q\in(-1,1)$, let $A\subset\R$ be a bounded open set with
Lebesgue measure $|A|$, and let $u>0$. Put
$d(u,A):=\inf_{a\in A}|u+a|=\dist(-u,A)$. Then
\[
 \PP(U-u\in A,\ V-u\in A)
 \leq\frac{|A|^2}{2\pi\sqrt{1-q^2}}
         \exp\left\{-\frac{d(u,A)^2}{1+|q|}\right\}.
\]
\end{lemma}

Let $X_N=(X_{N,i})_{i\in I_N}$ be a centred Gaussian vector with unit
variances and correlations $\rho_{N,ij}:=\E[X_{N,i}X_{N,j}]$,
$i,j\in I_N$. Define
\begin{equation*}
 \mathcal H_N(q):=\frac1{\sqrt{1-q^2}}
          \exp\left\{-\frac{a_N^2}{1+q}\right\},\qquad 0\leq q<1.
\end{equation*}
Note that $\mathcal H_N$ is increasing.

\begin{theorem}[Correlation criterion]\label{thm:comparison}
Assume that
\begin{equation*}
 m_N/N\longrightarrow1,
\end{equation*}
and that there is $\rho_*\in(0,1)$ such that
\begin{equation}\label{eq:comparison-correlation-assumptions}
 \max_{i\ne j}|\rho_{N,ij}|\leq\rho_*
 \quad\text{for all sufficiently large }N,
 \qquad T_N\longrightarrow0,
\end{equation}
where
\begin{equation}\label{eq:comparison-criterion}
 T_N:=\sum_{\substack{i,j\in I_N\\i\ne j}}
                 |\rho_{N,ij}|\,\mathcal H_N(|\rho_{N,ij}|).
\end{equation}
Then
\[
 \left(\sum_{i\in I_N}\delta_{(X_{N,i}-a_N)/b_N},
              \max_{i\in I_N}\frac{X_{N,i}-a_N}{b_N}\right)
       \Longrightarrow(\eta,H).
\]
\end{theorem}

\begin{proof}
Let $Y_N=(Y_{N,i})_{i\in I_N}$ be independent standard Gaussian
variables, independent of $X_N$. We apply \cref{lem:general-comparison}
with $X_N(0)=Y_N$ and $X_N(1)=X_N$. Then \eqref{eq:comparison-diagonal}
holds and $\Sigma_{N,ij}(1)-\Sigma_{N,ij}(0)=\rho_{N,ij}$ for $i\ne j$.

Since the coordinates of $Y_N$ are i.i.d.\ standard Gaussian and
$m_N/N\to1$, the choice \eqref{eq:rrg-levels} of $a_N,b_N$ yields
$(\mathcal Q_N(0),Q_N(0))\Rightarrow(\eta,H)$ by classical extreme value
theory; see, e.g., \cite[Proposition~3.21]{Resnick}.

Fix a bounded open set $S\subset[-K,K]$. For $i\ne j$, the pair
$(X_{N,i}(h),X_{N,j}(h))$ has unit variances and correlation
$h\rho_{N,ij}$. Since $a_Nb_N=1$, we have $d(a_N,b_NS)\geq a_N-Kb_N>0$
for large $N$ and $(a_N-Kb_N)^2\geq a_N^2-2K$. Hence
\cref{lem:bivariate-window} with $u=a_N$ and $A=b_NS$ gives, uniformly
in $i\ne j$ and $h\in[0,1]$,
\[
 \PP\bigl(X_{N,i}(h)\in a_N+b_NS,\ X_{N,j}(h)\in a_N+b_NS\bigr)
 \leq C_Sb_N^2\,\mathcal H_N(h|\rho_{N,ij}|)
 \leq C_Sb_N^2\,\mathcal H_N(|\rho_{N,ij}|),
\]
where $C_S=|S|^2\mathrm{e}^{2K}/(2\pi)$ and the last step uses that $\mathcal H_N$ is
increasing. Inserting this into
\eqref{eq:general-comparison-error} yields $\mathcal C_N(S)\leq C_ST_N\to0$
by \eqref{eq:comparison-correlation-assumptions}, and
\cref{lem:general-comparison} proves the assertion.
\end{proof}

{The condition $T_N\to0$ weighs the number of correlated pairs
against the strength of their correlations, since
$\mathcal H_N(q)$ is of order $ N^{-2/(1+q)}$. A weakly correlated pair has weight
about $N^{-2}$. Hence all $N^2$ such pairs together contribute little if
their correlations are polynomially small. A strongly correlated pair has
weight up to $N^{-2/(1+\rho_*)}$, so there must be polynomially fewer than
$N^{2/(1+\rho_*)}$ such pairs. In \cref{sec:fixed}, the weakly correlated
pairs are those far apart in the graph, and the strongly correlated pairs
are those at distance at most a small multiple of $\log N$. In
\cref{sec:gd}, all pairs are weakly correlated.}

\section{The membrane covariance}\label{sec:covariance}

{In this section we derive the covariance estimates used in the
proof of \cref{thm:rrg-extremes}; parts of them are also used in
\cref{sec:gd}. In \cref{sec:finite-volume,sec:heat} we recall the spectral
and heat-kernel representations of $M_G$, and in \cref{sec:tree} the
covariance of the membrane model on the infinite regular tree. In
\cref{sec:local} we show that $M_G$ is close to the tree covariance around
vertices with a tree-like neighbourhood. In \cref{sec:distant} we show that
$M_G$ is small for distant pairs, and we combine both estimates into the
two properties required by \cref{thm:comparison}: the bound
\eqref{eq:cov-input} on the covariances, and the bound \eqref{eq:rho-star}
on the correlations by a constant $\rho_*<1$.}

\subsection{The finite-volume model}\label{sec:finite-volume}

Throughout this section, $G=(V,E)$ is a finite connected $r$-regular
graph, with $r\geq3$ and $|V|=N$. We write $P=P_G$ and $L=L_G$,
and retain $H_0(V)$ and $M_G$ from Section~\ref{sec:introduction}.
The restriction of $L$ to $H_0(V)$ is strictly positive.

Write $\lambda_{H_0}$ for Lebesgue measure on the $(N-1)$-dimensional
hyperplane $H_0(V)$, and let $Z_G$ denote the normalising constant.
The field $\varphi=(\varphi_x)_{x\in V}$ with covariance
\eqref{eq:membrane-covariance} has density
\[
    \PP_G^{\MM}(\dd\varphi)
    =\frac1{Z_G}
      \exp\left\{-\frac12\langle\varphi,L^2\varphi\rangle\right\}
      \dd\lambda_{H_0}(\varphi).
\]
The energy is the same as for the zero-boundary model in
\cite{CDHRR}, but the constant mode is removed. The energy and
covariance satisfy
\[
 \langle\varphi,L^2\varphi\rangle=\langle L\varphi,L\varphi\rangle
 =\sum_{x\in V}(L\varphi)(x)^2,\quad
 \Cov_G^{\MM}(\varphi_x,\varphi_y)=M_G(x,y)=L_{H_0}^{-2}(x,y).
\]
Write $g_G(x,y)=L_{H_0}^{-1}(x,y)$ for the covariance
of the zero-average Gaussian free field.

Let $0=\lambda_0<\lambda_1\leq\cdots\leq\lambda_{N-1}$ be the eigenvalues of
$L$, and let $(u_i)_{i=0}^{N-1}$ be an orthonormal basis of eigenvectors in
$\ell^2(V)$, with $u_0=N^{-1/2}\mathbf 1$.  Then
\[
    g_G(x,y)=\sum_{i=1}^{N-1}\frac{u_i(x)u_i(y)}{\lambda_i},
    \qquad
    M_G(x,y)=\sum_{i=1}^{N-1}\frac{u_i(x)u_i(y)}{\lambda_i^2}.
\]

\subsection{Projected noise and heat kernels}\label{sec:heat}

For independent standard Gaussian variables $(\xi_x)_{x\in V}$, the
projection $\xi^0$ onto $H_0(V)$ satisfies
\[
    \xi_x^0=\xi_x-\frac1N\sum_{z\in V}\xi_z,
    \qquad \Cov(\xi_x^0,\xi_y^0)=\delta_{xy}-\frac1N.
\]
Writing $\Pi$ for the orthogonal projection onto the constants, we have
$\Cov(\xi^0)=I-\Pi$. Thus $\varphi=L^{-1}\xi^0$ on $H_0(V)$ gives
\[
    \Cov(\varphi)=L^{-1}(I-\Pi)L^{-1}=L_{H_0}^{-2}.
\]
This realises the zero-average membrane model.

Let $(X_t)_{t\geq0}$ be continuous-time simple random walk on $G$,
with rate-one exponential holding times and jump matrix $P$. Its generator
is $\mathcal L=P-I=-L$; for every function $f:V\to\R$,
\[
    (\mathcal L f)(x)
    =
    \sum_{y\in V} P(x,y)\bigl(f(y)-f(x)\bigr).
\]
Write $p_t^G(x,y)=\PP_x^G(X_t=y)$. The heat semigroup is $\mathrm{e}^{-tL}$, so
\begin{equation}\label{eq:finite-graph-spectral-decomposition}
    p_t^G(x,y)-\frac1N
    =\sum_{i=1}^{N-1}\mathrm{e}^{-\lambda_i t}u_i(x)u_i(y).
\end{equation}
Integrating the spectral terms gives
\begin{equation}\label{eq:finite-membrane-heat}
    g_G(x,y)=\int_0^\infty\left(p_t^G(x,y)-\frac1N\right)\dd t,
    \quad M_G(x,y)=\int_0^\infty t\left(p_t^G(x,y)-\frac1N\right)\dd t.
\end{equation}
Indeed, $\int_0^\infty t \mathrm{e}^{-\lambda t}\dd t=\lambda^{-2}$.
The corresponding zero-average Green-function representation is used in
\cite{AC} and \cite{HKM}.

{The representation \eqref{eq:finite-membrane-heat} of $M_G$ is the
basis of all covariance estimates below. We bound the integrand separately
for short and for long times. For short times, the heat kernel only
depends on the graph near $x$ and $y$. For long times, it is close to
$1/N$ by the spectral gap, see \cref{lem:mixing}. Compared with the
Gaussian free field, the factor $t$ increases the weight of long times,
but the exponential decay in \cref{lem:mixing} still makes their
contribution exponentially small in the cut-off time.}

Fix a positive gap bound $\gamma$ satisfying
\begin{equation}\label{eq:local-approximation-spectral-gap}
    \lambda_1(L_G)\geq\gamma>0.
\end{equation}
The following mixing bound is standard; see
\cite[Corollary~2.1.5]{SaloffCoste}.

\begin{lemma}\label{lem:mixing}
Under \eqref{eq:local-approximation-spectral-gap}, for every $x,y\in V$ and $t\geq0$,
\begin{equation}\label{eq:finite-kernel-mixing-bound}
    |p_t^G(x,y)-N^{-1}|\leq \mathrm{e}^{-\gamma t}.
\end{equation}
\end{lemma}

\begin{proof}
By \eqref{eq:finite-graph-spectral-decomposition} and the
Cauchy--Schwarz inequality,
\[
\begin{aligned}
 |p_t^G(x,y)-N^{-1}|
 &\leq \mathrm{e}^{-\lambda_1t}
       \Bigl(\sum_{i\geq1}u_i(x)^2\Bigr)^{1/2}
       \Bigl(\sum_{i\geq1}u_i(y)^2\Bigr)^{1/2}\\
 &=(1-N^{-1})\mathrm{e}^{-\lambda_1t}\leq \mathrm{e}^{-\gamma t}.
\end{aligned}
\]
\end{proof}

\subsection{The infinite regular tree}\label{sec:tree}

Let $\T_r$ be the infinite $r$-regular tree rooted at $o$. We write
$P_{\T}$ for the transition operator of its simple random walk,
$p_t^{\T_r}$ for the rate-one continuous-time kernel, and $d_{\T_r}$
for graph distance. By \cite{Woess} (see also \cite{CDHRR}), the Green
function of the walk is
\[
    g(x,y)=\sum_{n=0}^\infty P_{\T}^n(x,y)
    =\frac{r-1}{r-2}\left(\frac1{r-1}\right)^{d_{\T_r}(x,y)}.
\]
The infinite-volume membrane covariance of \cite{CDHRR} is
\[
    M_{\T_r}(x,y)=\sum_{n=0}^\infty(n+1)P_{\T}^n(x,y)
                =\sum_{z\in\T_r}g(x,z)g(z,y).
\]
Equivalently,
$M_{\T_r}(x,y)=\int_0^\infty t\,p_t^{\T_r}(x,y)\dd t$.

The variance $\sigma_{r,\MM}^2$ in \eqref{eq:rrg-sigma} is
$M_{\T_r}(o,o)$. In \cite{CDHRR}, the degree $m$ and
covariance $G$ correspond to $r$ and $M_{\T_r}$ here.

\begin{lemma}[{\cite[Lemma~9]{CDHRR}}]\label{lem:tree-covariance}
For all $x,y\in\T_r$, with $k=d_{\T_r}(x,y)$,
\begin{equation}\label{eq:tree-covariance}
    M_{\T_r}(x,y)
    =\frac{\big((k+1)r(r-2)+2\big)(r-1)^{1-k}}{(r-2)^3}.
\end{equation}
In particular,
\begin{equation*}
    \sigma_{r,\MM}^2
    =\frac{(r-1)((r-1)^2+1)}{(r-2)^3}.
\end{equation*}
Consequently, for fixed $r$,
\[
    M_{\T_r}(x,y)\asymp(k+1)(r-1)^{-k}.
\]
\end{lemma}

\subsection{Local tree approximation}\label{sec:local}

{In this subsection we compare $M_G(x,y)$ with the tree covariance
when the ball of radius $\ell$ around $x$ is isomorphic to the ball of
radius $\ell$ in $\T_r$ and $y$ lies in this ball. By
\eqref{eq:finite-membrane-heat} and its tree analogue, both covariances are
integrals of heat kernels against $t\,\dd t$, and we split these integrals
at a time $T$ proportional to $\ell$. Up to time $T$, the continuous-time
walk started at $x$ makes at most $\ell$ jumps, except on an event of
probability exponentially small in $\ell$. As long as it makes at most
$\ell$ jumps, it stays in the ball, where it has the same transition
probabilities as the walk on the tree. Hence the two heat kernels are
close up to time $T$. The subtraction of $1/N$ in
\eqref{eq:finite-membrane-heat}, which comes from the zero-average
constraint, contributes an error of order $T^2/N$ on this time interval.
After time $T$, both integrands are exponentially small in $T$: on $G$ by
the spectral gap and \cref{lem:mixing}, and on $\T_r$ because the spectrum
of $I-P_{\T}$ is bounded away from zero. The factor $t$ only adds
polynomial factors in $\ell$. Choosing $\ell$ of order $\log N$ makes all
errors polynomially small in $N$ (\cref{lem:local-approximation}). For
$y=x$, this shows that the variance at such vertices is close to
$\sigma_{r,\MM}^2$ (\cref{cor:diagonal}).}

For the finite graph $G$, assume
\eqref{eq:local-approximation-spectral-gap}.
For an integer $\ell\geq1$, the ball $B_G(x,\ell)$ is the induced
subgraph on vertices at graph distance at most $\ell$ from $x$.
A vertex $x$ is called $\ell$-good if the ball
$B_G(x,\ell)$ is isomorphic, as a rooted graph, to the ball
$B_{\T_r}(o,\ell)$. Otherwise $x$ is $\ell$-bad, and we write
$\bad_\ell(G)=\{x\in V:x\text{ is }\ell\text{-bad}\}$.

At an $\ell$-good vertex $x$, fix a rooted isomorphism between
$B_G(x,\ell)$ and $B_{\T_r}(o,\ell)$. For $y\in B_G(x,\ell)$, denote
its image by $y'$. Fix $\varepsilon>0$ for the logarithmic radius
\begin{equation}\label{eq:local-log-radius}
    \ell=\lfloor\varepsilon\log N\rfloor.
\end{equation}

In this subsection, $C$ and $c$ denote positive constants depending
only on $r,\gamma$, and $c'$ denotes a positive exponent depending
only on $r,\gamma,\varepsilon$. The constant $C$ may change between
estimates in the proof.

For local tree comparisons of the zero-average GFF, see
\cite{AC} and \cite{ConchonKerjan}.
The membrane estimate follows by splitting the weighted heat integral
\eqref{eq:finite-membrane-heat}.

\begin{lemma}\label{lem:local-approximation}
Under \eqref{eq:local-approximation-spectral-gap}, there are choices
of $C,c$ such that, for every $\ell$-good vertex $x$ and every
$y\in B_G(x,\ell)$,
\begin{equation}\label{eq:local-approximation}
    \left|M_G(x,y)-M_{\T_r}(o,y')\right|
    \leq C\left(\frac{\ell^2}{N}+\ell^2\mathrm{e}^{-c\ell}\right).
\end{equation}
At the radius \eqref{eq:local-log-radius}, there is a choice of $c'$ such that
\begin{equation}\label{eq:local-approximation-log-scale}
    \left|M_G(x,y)-M_{\T_r}(o,y')\right|\leq N^{-c'}
\end{equation}
for all sufficiently large $N$.
\end{lemma}

\begin{proof}
Poissonization gives
\begin{equation}\label{eq:continuous-kernel-finite}
    p_t^G(x,y)=\mathrm{e}^{-t}\sum_{n=0}^\infty \frac{t^n}{n!}P_G^n(x,y),
    \qquad
    p_t^{\T_r}(o,y')=\mathrm{e}^{-t}\sum_{n=0}^\infty \frac{t^n}{n!}P_{\T}^n(o,y').
\end{equation}
Because \(B_G(x,\ell)\) and \(B_{\T_r}(o,\ell)\) are rooted-isomorphic, every
path of length \(n\leq \ell\) starting at \(x\) stays inside \(B_G(x,\ell)\),
and the corresponding path counts agree with those on the tree.  Since both
graphs are \(r\)-regular, this gives
\begin{equation}\label{eq:local-path-count-identity}
    P_G^n(x,y)=P_{\T}^n(o,y')
    \qquad\text{for all }0\leq n\leq \ell .
\end{equation}
Equations \eqref{eq:continuous-kernel-finite} and
\eqref{eq:local-path-count-identity} imply, for every \(t\geq0\),
\begin{equation}\label{eq:kernel-difference-poisson-tail}
    |p_t^G(x,y)-p_t^{\T_r}(o,y')|
    \leq \mathrm{e}^{-t}\sum_{n>\ell}\frac{t^n}{n!}
        [P_G^n(x,y)+P_{\T}^n(o,y')]
    \leq2\PP(\Pois(t)>\ell).
\end{equation}

Choose \(\alpha>0\) with \(\mathrm{e}\alpha<1\), and set
\begin{equation}\label{eq:local-time-cutoff}
    T=\alpha\ell .
\end{equation}
For \(0\leq t\leq T\), the Poisson tail bound gives
\begin{equation}\label{eq:poisson-tail-local}
    \PP(\Pois(t)>\ell)
    \leq
    \PP(\Pois(T)>\ell)
    \leq
    \left(\frac{\mathrm{e}T}{\ell}\right)^\ell
    =
    (\mathrm{e}\alpha)^\ell
    \leq
    \mathrm{e}^{-c_1\ell}
\end{equation}
for some \(c_1>0\).  Hence, by \eqref{eq:kernel-difference-poisson-tail} and
\eqref{eq:poisson-tail-local},
\begin{equation}\label{eq:short-time-kernel-error}
    \int_0^T
    t\left|p_t^G(x,y)-p_t^{\T_r}(o,y')\right|\,\dd t
    \leq
    C T^2\mathrm{e}^{-c_1\ell}
    \leq
    C\ell^2\mathrm{e}^{-c_1\ell}.
\end{equation}

Splitting \eqref{eq:finite-membrane-heat} and its tree analogue at
\(T\) gives
\begin{equation}\label{eq:local-approximation-splitting}
\begin{aligned}
 |M_G(x,y)-M_{\T_r}(o,y')|
 &\leq\int_0^T t|p_t^G(x,y)-p_t^{\T_r}(o,y')|\dd t
             +\int_0^T\frac tN\dd t\\
 &\quad+\int_T^\infty t\left|p_t^G(x,y)-\frac1N\right|\dd t
             +\int_T^\infty t p_t^{\T_r}(o,y')\dd t.
\end{aligned}
\end{equation}
For the first term in \eqref{eq:local-approximation-splitting}, use
\eqref{eq:short-time-kernel-error}. The second term is
\begin{equation}\label{eq:zero-average-short-time-error}
    \int_0^T \frac{t}{N}\,\dd t
    =
    \frac{T^2}{2N}
    \leq
    C\frac{\ell^2}{N}.
\end{equation}

For the finite-graph tail in \eqref{eq:local-approximation-splitting},
\cref{lem:mixing} under \eqref{eq:local-approximation-spectral-gap} and
\eqref{eq:local-time-cutoff} give
\begin{equation}\label{eq:finite-graph-tail-bound}
    \int_T^\infty t\left|p_t^G(x,y)-\frac1N\right|\dd t
    \leq\int_T^\infty t \mathrm{e}^{-\gamma t}\dd t
    =\mathrm{e}^{-\gamma T}\left(\frac T\gamma+\frac1{\gamma^2}\right)
    \leq C\mathrm{e}^{-c_2\ell}
\end{equation}
for some \(c_2>0\).

For the tree tail, let $\kappa_r$ denote the bottom of the spectrum of
$I-P_{\T}$. By \cite{Woess}, the spectral radius of $P_{\T}$ is
$\|P_{\T}\|=2\sqrt{r-1}/r<1$, so
\begin{equation}\label{eq:tree-spectral-radius}
    \kappa_r=1-\frac{2\sqrt{r-1}}r>0.
\end{equation}
The spectral theorem therefore gives
\begin{equation}\label{eq:tree-heat-kernel-tail-pointwise}
    p_t^{\T_r}(o,y')
    =
    \langle \delta_o,\mathrm{e}^{-t(I-P_{\T})}\delta_{y'}\rangle
    \leq
    \mathrm{e}^{-\kappa_r t}.
\end{equation}
Equations \eqref{eq:tree-heat-kernel-tail-pointwise} and
\eqref{eq:local-time-cutoff} give
\begin{equation}\label{eq:tree-tail-bound}
    \int_T^\infty t p_t^{\T_r}(o,y')\dd t
    \leq\int_T^\infty t \mathrm{e}^{-\kappa_r t}\dd t
    =\mathrm{e}^{-\kappa_r T}\left(\frac T{\kappa_r}+\frac1{\kappa_r^2}\right)
    \leq C\mathrm{e}^{-c_3\ell}
\end{equation}
for some \(c_3>0\).

Substituting \eqref{eq:short-time-kernel-error},
\eqref{eq:zero-average-short-time-error}, \eqref{eq:finite-graph-tail-bound}
and \eqref{eq:tree-tail-bound} into \eqref{eq:local-approximation-splitting}
proves \eqref{eq:local-approximation} with $c=\min\{c_1,c_2,c_3\}$,
since $\ell\geq1$. For the radius \eqref{eq:local-log-radius},
\begin{equation}\label{eq:local-error-log-scale}
    \frac{\ell^2}{N}+\ell^2\mathrm{e}^{-c\ell}
    \leq
    C(\log N)^2\left(N^{-1}+N^{-c\varepsilon}\right).
\end{equation}
The right-hand side of \eqref{eq:local-error-log-scale} is bounded by
\(N^{-c'}\) for some \(c'=c'(r,\gamma,\varepsilon)>0\) and all large
\(N\). This proves \eqref{eq:local-approximation-log-scale}.
\end{proof}

\begin{corollary}\label{cor:diagonal}
Under \eqref{eq:local-approximation-spectral-gap}, for every $\ell$-good
vertex $x$ and the constants $C,c$ from \cref{lem:local-approximation},
\[
    |M_G(x,x)-\sigma_{r,\MM}^2|
    \leq C\left(\frac{\ell^2}{N}+\ell^2\mathrm{e}^{-c\ell}\right).
\]
At the radius \eqref{eq:local-log-radius}, there is
$c_{\mathrm{diag}}=c_{\mathrm{diag}}(r,\gamma,\varepsilon)>0$ such that
\begin{equation*}
    |M_G(x,x)-\sigma_{r,\MM}^2|\leq N^{-c_{\mathrm{diag}}}
\end{equation*}
for all sufficiently large $N$.
\end{corollary}

\begin{proof}
Apply \cref{lem:local-approximation} with $y=x$ and $y'=o$, and use
$M_{\T_r}(o,o)=\sigma_{r,\MM}^2$.
\end{proof}

{In particular, at vertices with a tree-like neighbourhood of
logarithmic radius, the variance of the field differs from
$\sigma_{r,\MM}^2$ by a polynomially small amount. Since only a relative
error of order $1/\log N$ would be visible on the fluctuation scale, this
is why $\sigma_{r,\MM}$ is the correct normalisation in
\cref{thm:rrg-extremes}.}

\subsection{Distant pairs and the covariance input}\label{sec:distant}

{\Cref{lem:local-approximation} only covers nearby pairs. We first
show that two vertices at distance larger than
$L_N=\lfloor\varepsilon\log N\rfloor$ have a polynomially small covariance
(\cref{lem:far-pair}). To get from one to the other, the walk needs more
than $L_N$ jumps, which is unlikely before a time of order $L_N$. After
that time, the spectral gap takes over. We then combine the close and far
estimates with the explicit tree covariance. This gives the two inputs for
\cref{thm:comparison}: a bound on the covariances (\cref{prop:cov-input})
and a bound $\rho_*<1$ on the correlations (\cref{lem:rho-star}). On the
tree, the correlation decreases with the distance, so the largest
correlation is between neighbours.}

The Gaussian comparison sum also includes pairs beyond the logarithmic
radius. We keep the gap hypothesis
\eqref{eq:local-approximation-spectral-gap}, fix $\varepsilon>0$, and set
\begin{equation}\label{eq:far-pair-LN}
    L_N=\lfloor\varepsilon\log N\rfloor.
\end{equation}

\begin{lemma}\label{lem:far-pair}
Under \eqref{eq:local-approximation-spectral-gap}, there is
$q_{\mathrm{far}}=q_{\mathrm{far}}(r,\gamma,\varepsilon)>0$ such that,
for all sufficiently large $N$ and all $x,y\in V$ with
$d_G(x,y)>L_N$,
\begin{equation}\label{eq:far-pair-bound}
    |M_G(x,y)|\leq N^{-q_{\mathrm{far}}}.
\end{equation}
\end{lemma}

\begin{proof}
Set
\begin{equation}\label{eq:far-pair-T}
    T=\frac{L_N}{2\mathrm{e}}.
\end{equation}
By \eqref{eq:finite-membrane-heat},
\begin{equation}\label{eq:far-pair-split}
    |M_G(x,y)|
    \leq\int_0^T t\left|p_t^G(x,y)-\frac1N\right|\dd t
       +\int_T^\infty t\left|p_t^G(x,y)-\frac1N\right|\dd t
    =:I_1+I_2.
\end{equation}

For $I_1$ in \eqref{eq:far-pair-split}, more than $L_N$ jumps are
needed to reach $y$ from $x$, since $d_G(x,y)>L_N$. Hence, for $0\leq t\leq T$,
\begin{equation}\label{eq:far-pair-heat-short}
    p_t^G(x,y)
    \leq
    \PP(\operatorname{Pois}(t)>L_N)
    \leq
    \PP(\operatorname{Pois}(T)>L_N).
\end{equation}
The Poisson tail bound, with $T$ from \eqref{eq:far-pair-T}, gives
\begin{equation}\label{eq:far-pair-poisson}
    \PP(\operatorname{Pois}(T)>L_N)
    \leq
    \left(\frac{\mathrm{e}T}{L_N}\right)^{L_N}
    =
    2^{-L_N}.
\end{equation}
Thus \eqref{eq:far-pair-heat-short} and \eqref{eq:far-pair-poisson} give
\begin{equation*}
    p_t^G(x,y)\leq 2^{-L_N},
    \qquad 0\leq t\leq T.
\end{equation*}
Therefore
\begin{equation}\label{eq:far-pair-short-bound}
    I_1\leq\int_0^T t\left(p_t^G(x,y)+\frac1N\right)\dd t
       \leq\frac{T^2}{2}2^{-L_N}+\frac{T^2}{2N}.
\end{equation}

For $I_2$ in \eqref{eq:far-pair-split}, \cref{lem:mixing} gives
\begin{equation}\label{eq:far-pair-tail-bound}
    I_2\leq\int_T^\infty t \mathrm{e}^{-\gamma t}\dd t
       =\mathrm{e}^{-\gamma T}\left(\frac T\gamma+\frac1{\gamma^2}\right).
\end{equation}

Substituting \eqref{eq:far-pair-LN} and \eqref{eq:far-pair-T} into
\eqref{eq:far-pair-short-bound} and \eqref{eq:far-pair-tail-bound} gives
\begin{align}
    T^2 2^{-L_N}&\leq C(\log N)^2N^{-\varepsilon\log2+o(1)},
       \label{eq:far-pair-short-power}\\
    \frac{T^2}{N}&\leq C(\log N)^2N^{-1},
       \label{eq:far-pair-zero-average-power}\\
    \mathrm{e}^{-\gamma T}\left(\frac T\gamma+\frac1{\gamma^2}\right)
       &\leq C(\log N)N^{-\gamma\varepsilon/(2\mathrm{e})+o(1)}.
       \label{eq:far-pair-tail-power}
\end{align}
Choose
\begin{equation*}
    0<q_{\mathrm{far}}
    <
    \min\left\{
        \varepsilon\log 2,\,
        1,\,
        \frac{\gamma\varepsilon}{2\mathrm{e}}
    \right\}.
\end{equation*}
Then the logarithmic factors in
\eqref{eq:far-pair-short-power}, \eqref{eq:far-pair-zero-average-power}, and
\eqref{eq:far-pair-tail-power} are absorbed into the powers of $N$.  Hence, for
all sufficiently large $N$,
\begin{equation*}
    I_1+I_2\leq N^{-q_{\mathrm{far}}}.
\end{equation*}
Equation \eqref{eq:far-pair-split} now gives \eqref{eq:far-pair-bound}.
\end{proof}

With $L_N$ from \eqref{eq:far-pair-LN}, let $V_N^{\good}$ be any set of
$4L_N$-good vertices,
\begin{equation}\label{eq:cov-good-vertices}
    V_N^{\good}\subseteq V\setminus\bad_{4L_N}(G).
\end{equation}
We use $C$ for a positive upper-bound constant and $c_0,q$ for positive
exponents, all depending only on $r,\gamma,\varepsilon$.

\begin{proposition}\label{prop:cov-input}
Under \eqref{eq:local-approximation-spectral-gap} and \eqref{eq:cov-good-vertices},
with $L_N$ from \eqref{eq:far-pair-LN}, the constants $C,c_0,q$ can be
chosen so that, for all sufficiently large $N$ and all distinct
$x,y\in V_N^{\good}$,
\begin{equation}\label{eq:cov-input}
    \frac{|M_G(x,y)|}{\sigma_{r,\MM}^2}
    \leq
    C(1+d_G(x,y))(r-1)^{-d_G(x,y)}\one_{\{d_G(x,y)\leq L_N\}}
    +N^{-q}.
\end{equation}
Moreover,
\begin{equation}\label{eq:diagonal-input}
    \sup_{x\in V_N^{\good}}|M_G(x,x)-\sigma_{r,\MM}^2|\leq N^{-c_0}.
\end{equation}
\end{proposition}

\begin{proof}
The diagonal estimate \eqref{eq:diagonal-input} follows from
\cref{cor:diagonal}, since every $x\in V_N^{\good}$ is $4L_N$-good.  Let
$c_{\mathrm{loc}}>0$ be the exponent obtained from the local approximation with
radius $4L_N$, and let $q_{\mathrm{far}}>0$ be the exponent from
\cref{lem:far-pair}.  We choose
\[
    c_0\leq c_{\mathrm{diag}},
    \qquad
    q\leq \min\{c_{\mathrm{loc}},q_{\mathrm{far}}\}.
\]

Let $x\neq y\in V_N^{\good}$ and set $k=d_G(x,y)$.  If $k\leq L_N$, then $y$
lies inside the $4L_N$-tree-like ball around $x$, and
\cref{lem:local-approximation} gives
\[
    |M_G(x,y)|
    \leq M_{\T_r}(o,y')+N^{-c_{\mathrm{loc}}},
    \qquad d_{\T_r}(o,y')=k.
\]
By \cref{lem:tree-covariance},
\[
    M_{\T_r}(o,y')\leq C(k+1)(r-1)^{-k}.
\]
If $k>L_N$, \cref{lem:far-pair} gives $|M_G(x,y)|\leq N^{-q_{\mathrm{far}}}$.
Combining these bounds proves \eqref{eq:cov-input}, after adjusting $C$
and decreasing $q$ if necessary.
\end{proof}

For the graph and good-vertex set of \cref{prop:cov-input}, put
\begin{equation}\label{eq:rho-star-choice}
    \rho_1=\frac{2(r-1)}{(r-1)^2+1},\qquad
    \delta=\frac{1-\rho_1}{4},\qquad
    \rho_*=\max\left\{\rho_1+\delta,\frac12\right\}<1.
\end{equation}

\begin{lemma}\label{lem:rho-star}
Under \eqref{eq:local-approximation-spectral-gap} and \eqref{eq:cov-good-vertices},
with $L_N$ from \eqref{eq:far-pair-LN} and $\rho_*$ from
\eqref{eq:rho-star-choice}, for all sufficiently large $N$ and all distinct
$x,y\in V_N^{\good}$,
\begin{equation}\label{eq:rho-star}
    \left|
    \frac{M_G(x,y)}{\sqrt{M_G(x,x)M_G(y,y)}}
    \right|
    \leq \rho_*.
\end{equation}
\end{lemma}

\begin{proof}
On the infinite tree, for $y_k$ at distance $k$ from $o$, put
$m_k=M_{\T_r}(o,y_k)$. By \eqref{eq:tree-covariance},
\[
    \rho_k^{\T}:=\frac{m_k}{m_0}
    =\frac{\big((k+1)r(r-2)+2\big)(r-1)^{-k}}{(r-1)^2+1}.
\]
Set $A=r-1\geq2$ and $B=r(r-2)=A^2-1$.  Then, for $k\geq1$,
\[
    \rho_k^{\T}=\frac{((k+1)B+2)A^{-k}}{A^2+1},
    \qquad \frac{\rho_{k+1}^{\T}}{\rho_k^{\T}}
       =\frac{(k+2)B+2}{(k+1)B+2}\cdot\frac1A.
\]
This ratio is at most one because
\[
    A((k+1)B+2)-((k+2)B+2)
    =((A-1)k+(A-2))B+2(A-1)\geq0.
\]
Hence $\rho_k^{\T}$ is decreasing for $k\geq1$, and
\[
    \sup_{k\geq1}\rho_k^{\T}
    =\rho_1^{\T}
    =\frac{2(r-1)}{(r-1)^2+1}=\rho_1<1.
\]
By \eqref{eq:diagonal-input},
$M_G(x,x)\geq\sigma_{r,\MM}^2-N^{-c_0}$ for all $x\in V_N^{\good}$.

If $1\leq d_G(x,y)\leq L_N$, then \cref{lem:local-approximation}
and the tree-correlation bound just proved give
\[
    |M_G(x,y)|\leq \sigma_{r,\MM}^2\rho_1+N^{-c_{\mathrm{loc}}}.
\]
Therefore
\[
    \left|
    \frac{M_G(x,y)}{\sqrt{M_G(x,x)M_G(y,y)}}
    \right|
    \leq
    \frac{\sigma_{r,\MM}^2\rho_1+N^{-c_{\mathrm{loc}}}}
         {\sigma_{r,\MM}^2-N^{-c_0}}
    \leq \rho_1+\delta
\]
for all large $N$.  If $d_G(x,y)>L_N$, then \cref{lem:far-pair} gives
$|M_G(x,y)|\leq N^{-q_{\mathrm{far}}}$, and hence
\[
    \left|
    \frac{M_G(x,y)}{\sqrt{M_G(x,x)M_G(y,y)}}
    \right|
    \leq \frac{N^{-q_{\mathrm{far}}}}{\sigma_{r,\MM}^2-N^{-c_0}}\leq \frac12
\]
for all large $N$. The two bounds prove \eqref{eq:rho-star} for the
choice \eqref{eq:rho-star-choice}.
\end{proof}

\section{Extremes on random regular graphs}\label{sec:fixed}

Throughout this section, $r\geq3$ is fixed. The levels $a_N,b_N$ and
the tree variance $\sigma_{r,\MM}^2$ are given by
\eqref{eq:rrg-levels} and \eqref{eq:rrg-sigma}.

{In this section we prove \cref{thm:rrg-extremes}. We first fix a
deterministic sequence of graphs and identify the properties needed for
the proof: a spectral gap bounded away from zero, and a bound $N^\beta$ on
the number of vertices whose neighbourhood of radius $4L_N$, with
$L_N=\lfloor\varepsilon\log N\rfloor$, is not a tree. In
\cref{sec:exceptional} we show that such a set of vertices carries no
extreme values if $\beta$ is small, and we recall a bound on the number of
such vertices in random regular graphs. In \cref{sec:graph-event} we choose
the parameters and show that the random regular graph has both properties
with high probability. In \cref{sec:proof-fixed} we apply
\cref{thm:comparison} to the field on the remaining vertices, using the
covariance estimates of \cref{sec:covariance}, and we show that adding back
the removed vertices does not change the limit.}

\subsection{Exceptional vertices and exploration}\label{sec:exceptional}

{The covariance estimates of \cref{sec:covariance} do not apply to
vertices without a tree-like neighbourhood. At such vertices the variance
may differ from $\sigma_{r,\MM}^2$, and it may even be larger. We only use
the bound $M_G(x,x)\leq\gamma^{-2}$, which follows from the spectral gap.
If there are at most $N^\beta$ such vertices with
$\beta<\sigma_{r,\MM}^2\gamma^2$, a union bound shows that none of them
reaches the extremal level (\cref{lem:bad-vertices}). We then recall from
\cite{HKM} that a random regular graph has few vertices without a
tree-like neighbourhood (\cref{lem:exploration-bad}).}

Fix $\gamma>0$ and $\beta>0$.
Let $G_N=(V_N,E_N)$ be a sequence of connected $r$-regular graphs
with $V_N=[N]$, let $\varphi^{(N)}$ be its zero-average membrane model,
and let $B_N\subseteq V_N$. We assume that, for all sufficiently large $N$,
\begin{equation}\label{eq:bad-vertex-assumptions}
    \lambda_1(I-P_{G_N})\geq\gamma,\qquad |B_N|\leq N^\beta.
\end{equation}
Maxima over empty vertex sets are assigned the value $-\infty$.
We also require
\begin{equation}\label{eq:bad-exponent-condition}
    \beta<\sigma_{r,\MM}^2\gamma^2.
\end{equation}

\begin{lemma}\label{lem:bad-vertices}
Under \eqref{eq:bad-vertex-assumptions} and \eqref{eq:bad-exponent-condition},
for every fixed $t\in\R$,
\begin{equation}\label{eq:bad-vertices-max}
    \PP_{G_N}^{\MM}\left(
        \max_{x\in B_N}\varphi_x^{(N)}
        >\sigma_{r,\MM}(a_N+t b_N)
    \right)\longrightarrow0.
\end{equation}
Moreover, for every bounded interval $S\subset\R$,
\[
    \PP_{G_N}^{\MM}\left(
        \sum_{x\in B_N}
        \one_{\{(\varphi_x^{(N)}/\sigma_{r,\MM}-a_N)/b_N\in S\}}>0
    \right)
    \longrightarrow0.
\]
\end{lemma}

\begin{proof}
Let
$0=\lambda_0<\lambda_1\leq\cdots\leq\lambda_{N-1}$ be the eigenvalues
of $I-P_{G_N}$, with orthonormal eigenvectors $(u_i)_{i=0}^{N-1}$
and $u_0=N^{-1/2}\mathbf 1$. By \eqref{eq:bad-vertex-assumptions},
for every vertex $x$,
\[
 M_{G_N}(x,x)=\sum_{i=1}^{N-1}\frac{u_i(x)^2}{\lambda_i^2}
 \leq\gamma^{-2}\sum_{i=1}^{N-1}u_i(x)^2
 =\gamma^{-2}(1-N^{-1})\leq\gamma^{-2}.
\]
Set $u_N(t)=\sigma_{r,\MM}(a_N+t b_N)$. Since $b_N=a_N^{-1}$ and
$a_N^2=2\log N+O(\log\log N)$,
\[
    u_N(t)^2
    =
    2\sigma_{r,\MM}^2\log N+O(\log\log N).
\]
The Gaussian tail bound gives, uniformly in $x$,
\[
 \PP_{G_N}^{\MM}\left(\varphi_x^{(N)}>u_N(t)\right)
 \leq\exp\left\{-\frac{u_N(t)^2}{2\gamma^{-2}}\right\}
 =N^{-\sigma_{r,\MM}^2\gamma^2+o(1)}.
\]
A union bound gives
\[
 \PP_{G_N}^{\MM}\left(\max_{x\in B_N}\varphi_x^{(N)}>u_N(t)\right)
 \leq |B_N|N^{-\sigma_{r,\MM}^2\gamma^2+o(1)}
 \leq N^{\beta-\sigma_{r,\MM}^2\gamma^2+o(1)}.
\]
This tends to zero by \eqref{eq:bad-exponent-condition}.
Let $s_-:=\inf S$. If $(\varphi_x^{(N)}/\sigma_{r,\MM}-a_N)/b_N\in S$,
then $\varphi_x^{(N)}\geq\sigma_{r,\MM}(a_N+s_-b_N)$.
The second assertion follows from \eqref{eq:bad-vertices-max} with $t=s_-$.
\end{proof}

For the exploration estimate of \cite{HKM}, let $G_N$ be
uniform among the simple $r$-regular graphs on $V_N=[N]$, with $rN$
even. Let $\ell=\ell_N$
be a positive integer satisfying
\begin{equation}\label{eq:exploration-radius}
    \ell\leq\frac12\log_{r-1}N.
\end{equation}
Here $C=C(r)<\infty$ denotes a positive constant.
{We now use the viewpoint of the configuration model, in particular its generation process, to study the neighborhood of a vertex. In the upcoming proof we describe in detail how this is done.}
\begin{lemma}[{\cite[Lemma~4.2]{HKM}}]\label{lem:exploration-bad}
For the radius in \eqref{eq:exploration-radius}, $C$ can be chosen so
that, for all $z>0$ and all sufficiently large $N$,
\begin{equation}\label{eq:exploration-bad-count}
    \PP\left(
        |\bad_\ell(G_N)|\geq z (r-1)^{2\ell}
    \right)
    \leq
    \frac{C}{z}.
\end{equation}
In particular, for every fixed $\alpha>0$,
\[
    |\bad_\ell(G_N)|
    \leq
    N^\alpha (r-1)^{2\ell}
\]
with probability tending to one.
\end{lemma}

\begin{proof}
In the configuration model \cite{vdH}, attach $r$ half-edges to each vertex
in $[N]$ and choose a uniform perfect matching of the $rN$ half-edges.  The
resulting random multigraph is denoted by $\mathcal G_N^{\conf}$.

Fix a vertex $x$. The breadth-first exploration of
\cite{HKM} reveals all half-edges incident to vertices at
distance at most $\ell$ from $x$.
Vertices first discovered at distance $\ell+1$ are recorded, but their
remaining half-edges are not explored. This also reveals edges between
vertices on the boundary of the radius-$\ell$ ball. A collision occurs
when the partner of the current half-edge belongs to a vertex already
discovered. If there is no collision during this exploration, the induced
radius-$\ell$ ball is a tree, and $x$ is $\ell$-good.

The radius-$\ell$ ball in $\T_r$ has
$1+r\sum_{j=0}^{\ell-1}(r-1)^j\leq C_r(r-1)^\ell$ vertices, so
exposing all possible collisions inside the ball requires at most $K_\ell\leq C_r(r-1)^\ell$ matched pairs of half-edges.

Before the first collision, the number of unmatched half-edges incident to
already discovered vertices is at most $C_r(r-1)^\ell$.  At any exploration
step, the partner of the currently explored half-edge is chosen uniformly among
the remaining unmatched half-edges. By \eqref{eq:exploration-radius},
$(r-1)^\ell\leq N^{1/2}$, so at least $c_rN$ unmatched half-edges remain
for all sufficiently large $N$. The conditional probability that the next
pairing creates a collision is therefore at most $C_r(r-1)^\ell/N$.
Taking a union bound over the at most $K_\ell$ exploration steps yields
\[
    \PP_{\conf}\left(x\in\bad_\ell(\mathcal G_N^{\conf})\right)
    \leq
    C_r\frac{(r-1)^{2\ell}}{N}.
\]
Summing over all $x\in[N]$, we obtain
\[
    \E_{\conf}\left[
        |\bad_\ell(\mathcal G_N^{\conf})|
    \right]
    \leq
    C_r(r-1)^{2\ell}.
\]

Conditioning the configuration model on the event $\Simple$ that it has
no loops and no multiple edges gives the uniform simple $r$-regular graph. For fixed $r$, the standard simplicity
estimate in \cite{vdH} gives $\PP_{\conf}(\Simple)\geq c_r>0$ uniformly
in $N$. Hence, for every event $A$,
\[
    \PP_{\conf}(A\mid \Simple)
    \leq
    c_r^{-1}\PP_{\conf}(A).
\]
For the event $A_{\ell,z}=\{|\bad_\ell(\mathcal G_N^{\conf})|
\geq z(r-1)^{2\ell}\}$, conditioning and Markov's inequality give
\[
 \PP\left(|\bad_\ell(G_N)|\geq z(r-1)^{2\ell}\right)
 =\PP_{\conf}(A_{\ell,z}\mid\Simple)
 \leq c_r^{-1}\PP_{\conf}(A_{\ell,z})\leq C/z.
\]
This proves \eqref{eq:exploration-bad-count}; taking $z=N^\alpha$
gives the high-probability statement.
\end{proof}

\subsection{The high-probability graph event}\label{sec:graph-event}

{We now show that the random regular graph has, with high
probability, the two properties used in \cref{sec:exceptional}. The
spectral gap follows from Friedman's theorem \cite{Friedman}, and the bound
on the number of vertices without a tree-like neighbourhood from
\cref{lem:exploration-bad}. This also fixes the parameters
$\gamma,\varepsilon,\alpha,\beta$ used in the proof of
\cref{thm:rrg-extremes}.}

Let $G_N=(V_N,E_N)$ be uniform among the simple $r$-regular graphs
on $V_N=[N]$, where $rN$ is even.

Fix a constant $\gamma$ satisfying
\begin{equation}\label{eq:fixed-gap-choice}
    0<\gamma<1-\frac{2\sqrt{r-1}}r,
\end{equation}
and retain the constant $\rho_*<1$, depending only on $r$, from
\cref{lem:rho-star}.

\begin{lemma}[{\cite[Corollary~1.4]{Friedman}}]\label{lem:fixed-spectral-gap}
For the choice \eqref{eq:fixed-gap-choice}, with probability tending to one,
\begin{equation}\label{eq:rrg-spectral-gap}
    \lambda_1(I-P_{G_N})\geq\gamma.
\end{equation}
\end{lemma}

We choose $\varepsilon>0$ sufficiently small so that
\begin{equation}\label{eq:rrg-epsilon-conditions}
    4\varepsilon\log(r-1)<\frac12,
    \qquad
    \varepsilon\log(r-1)<\frac{2}{1+\rho_*}-1,
    \qquad
    8\varepsilon\log(r-1)<\min\{1,\sigma_{r,\MM}^2\gamma^2\}.
\end{equation}
{The first condition ensures that \cref{lem:exploration-bad} applies
at radius $4L_N$. The second condition is used to control the pairs at
distance at most $L_N$ in the comparison sum $T_N$, see
\eqref{eq:rrg-near-sum-2}. The third condition allows the choice of
$\alpha,\beta$ in \eqref{eq:rrg-alpha-beta-choice}. There, $\beta<1$
ensures that almost all vertices have a tree-like neighbourhood, and
$\beta<\sigma_{r,\MM}^2\gamma^2$ is the condition of
\cref{lem:bad-vertices}.}
Choose $\alpha>0$ and $\beta>0$ such that
\begin{equation}\label{eq:rrg-alpha-beta-choice}
    \alpha+8\varepsilon\log(r-1)
    <\beta<\min\{1,\sigma_{r,\MM}^2\gamma^2\}.
\end{equation}
As in \eqref{eq:far-pair-LN}, set
\begin{equation}\label{eq:rrg-LN}
    L_N=\lfloor\varepsilon\log N\rfloor.
\end{equation}
For simple $r$-regular graphs $G$ on $V_N$, define the sets of graph
realisations
\begin{equation}\label{eq:rrg-good-event}
    \Omega_N
    :=\left\{
        G:\ G\text{ is connected},\ 
        \lambda_1(I-P_G)\geq\gamma,\ 
        |\bad_{4L_N}(G)|\leq N^\beta
    \right\}.
\end{equation}
\begin{proposition}\label{prop:rrg-high-probability-event}
For the graph sets \eqref{eq:rrg-good-event},
$\PP(G_N\in\Omega_N)\to1$ as $N\to\infty$.
\end{proposition}

\begin{proof}
The spectral-gap assertion follows from
\cref{lem:fixed-spectral-gap}. This bound also implies that the graph
is connected, since a disconnected graph has a second zero Laplacian
eigenvalue.

Set
\begin{equation}\label{eq:rrg-ellN}
    \ell_N=4L_N.
\end{equation}
The first condition in \eqref{eq:rrg-epsilon-conditions} implies that
\begin{equation*}
    \ell_N\leq \frac12\log_{r-1}N
\end{equation*}
for all sufficiently large $N$.  Hence \cref{lem:exploration-bad} applies.  For
every fixed $\alpha>0$, with probability tending to one,
\begin{equation}\label{eq:rrg-bad-exploration}
    |\bad_{\ell_N}(G_N)|
    \leq
    N^\alpha (r-1)^{2\ell_N}.
\end{equation}
Equations \eqref{eq:rrg-ellN} and \eqref{eq:rrg-LN} give
\begin{equation}\label{eq:rrg-bad-exponent}
    (r-1)^{2\ell_N}
    =
    (r-1)^{8L_N}
    \leq
    N^{8\varepsilon\log(r-1)}.
\end{equation}
Combining \eqref{eq:rrg-bad-exploration} and \eqref{eq:rrg-bad-exponent} gives
\begin{equation}\label{eq:rrg-bad-power}
    |\bad_{\ell_N}(G_N)|
    \leq
    N^{\alpha+8\varepsilon\log(r-1)}
\end{equation}
with probability tending to one.

By \eqref{eq:rrg-alpha-beta-choice}, \eqref{eq:rrg-bad-power} implies
$|\bad_{4L_N}(G_N)|\leq N^\beta$ with probability tending to one.
Together with \eqref{eq:rrg-spectral-gap}, this verifies all conditions
in \eqref{eq:rrg-good-event} with probability tending to one.
\end{proof}

\subsection{Proof of the fixed-degree theorem}\label{sec:proof-fixed}

{The proof has four steps. First, by \cref{lem:bad-vertices}, the
vertices without a tree-like neighbourhood of radius $4L_N$ do not reach
the extremal level, and we restrict the field to the remaining set $W_N$.
Second, we standardise the field on $W_N$ and verify the assumptions of
\cref{thm:comparison}. The correlations are bounded by $\rho_*$ by
\cref{lem:rho-star}. To show $T_N\to0$, we treat pairs at distance at most
$L_N$ and pairs at larger distance separately, using \cref{prop:cov-input}.
Third, we replace the individual standard deviations by $\sigma_{r,\MM}$.
By \eqref{eq:diagonal-input} they differ by a polynomially small amount,
which does not affect the limit since $a_N^2$ is of order $\log N$.
Fourth, we add back the vertices removed in the first step.}

\begin{proof}[Proof of \cref{thm:rrg-extremes}]
Fix a sequence of graph realisations $G_N\in\Omega_N$, with $\Omega_N$
from \eqref{eq:rrg-good-event}, and set
\begin{equation*}
    W_N:=V_N\setminus\bad_{4L_N}(G_N).
\end{equation*}
By \eqref{eq:rrg-good-event} and \eqref{eq:rrg-alpha-beta-choice},
\begin{equation}\label{eq:rrg-bad-size}
    |V_N\setminus W_N|\leq N^\beta,
    \qquad
    \beta<\sigma_{r,\MM}^2\gamma^2.
\end{equation}
Since $\beta<1$, we also have
\begin{equation}\label{eq:rrg-good-size}
    \frac{|W_N|}{N}\longrightarrow1.
\end{equation}

By \cref{lem:bad-vertices} and
\eqref{eq:rrg-bad-size}, for every fixed $t\in\R$,
\begin{equation}\label{eq:rrg-bad-max-negligible}
    \PP_{G_N}^{\MM}\left(
        \max_{x\in V_N\setminus W_N}\varphi_x^{(N)}
        >
        \sigma_{r,\MM}(a_N+t b_N)
    \right)
    \longrightarrow0.
\end{equation}
Moreover, for every bounded interval $S\subset\R$,
\begin{equation}\label{eq:rrg-bad-process-negligible}
    \PP_{G_N}^{\MM}\left(
        \sum_{x\in V_N\setminus W_N}
        \one_{\{(\varphi_x^{(N)}/\sigma_{r,\MM}-a_N)/b_N\in S\}}>0
    \right)
    \longrightarrow0.
\end{equation}
Put
\begin{equation*}
    \widehat Z_x^{(N)}
    =
    \frac{\varphi_x^{(N)}}{\sqrt{M_{G_N}(x,x)}},
    \qquad x\in W_N.
\end{equation*}
Since every $x\in W_N$ is $4L_N$-good, \eqref{eq:diagonal-input} gives
$c_0>0$ such that
\begin{equation}\label{eq:rrg-diagonal-estimate}
    \sup_{x\in W_N}
    |M_{G_N}(x,x)-\sigma_{r,\MM}^2|
    \leq
    N^{-c_0}
\end{equation}
for all sufficiently large $N$.  Therefore
\begin{equation}\label{eq:rrg-normalization-error}
    \Delta_N
    :=
    \sup_{x\in W_N}
    \left|
        \frac{\sqrt{M_{G_N}(x,x)}}{\sigma_{r,\MM}}-1
    \right|
    \leq
    C N^{-c_0}.
\end{equation}
Since $a_N^2=2\log N+O(\log\log N)$, \eqref{eq:rrg-normalization-error} implies
\begin{equation*}
    \Delta_N a_N^2\longrightarrow0. 
\end{equation*}
The common normalisation is
\begin{equation*}
    Z_x^{(N)}
    =
    \frac{\varphi_x^{(N)}}{\sigma_{r,\MM}}.
\end{equation*}

For $x\neq y$ in $W_N$, set
\begin{equation*}
    \rho_{xy}^{(N)}
    =
    \Cov_{G_N}^{\MM}
    \left(
        \widehat Z_x^{(N)},\widehat Z_y^{(N)}
    \right)
    =
    \frac{M_{G_N}(x,y)}
    {\sqrt{M_{G_N}(x,x)M_{G_N}(y,y)}}.
\end{equation*}
Lemma~\ref{lem:rho-star} gives, for all sufficiently large $N$,
\begin{equation}\label{eq:rrg-rhostar-bound}
    |\rho_{xy}^{(N)}|\leq\rho_*,
    \qquad x\neq y,\ x,y\in W_N.
\end{equation}

The sum in \eqref{eq:comparison-criterion} is
\begin{equation*}
    T_N
    :=
    \sum_{\substack{x,y\in W_N\\x\neq y}}
    |\rho_{xy}^{(N)}|
    \frac{1}{\sqrt{1-|\rho_{xy}^{(N)}|^2}}
    \exp\left\{-\frac{a_N^2}{1+|\rho_{xy}^{(N)}|}\right\}.
\end{equation*}
Decompose
\begin{equation}\label{eq:rrg-comparison-split}
    T_N=T_N^{\mathrm{near}}+T_N^{\mathrm{far}},
\end{equation}
where $T_N^{\mathrm{near}}$ is the contribution of pairs with
$d_{G_N}(x,y)\leq L_N$, and $T_N^{\mathrm{far}}$ is the contribution of pairs
with $d_{G_N}(x,y)>L_N$.

By \eqref{eq:cov-input} and
\eqref{eq:rrg-diagonal-estimate},
there exist constants $C<\infty$ and $q>0$ such that, whenever
$1\leq d_{G_N}(x,y)=k\leq L_N$,
\begin{equation}\label{eq:rrg-near-correlation}
    |\rho_{xy}^{(N)}|
    \leq
    C(k+1)(r-1)^{-k}+C N^{-q}.
\end{equation}
Moreover, every $r$-regular graph satisfies
\begin{equation}\label{eq:rrg-sphere-bound}
    |\{y\in V_N:d_{G_N}(x,y)=k\}|
    \leq
    r(r-1)^{k-1}
    \leq
    C(r-1)^k .
\end{equation}
Using \eqref{eq:rrg-rhostar-bound}, \eqref{eq:rrg-near-correlation}, and
\eqref{eq:rrg-sphere-bound}, we obtain
\begin{equation}\label{eq:rrg-near-sum-1}
    T_N^{\mathrm{near}}
    \leq
    C
    \exp\left\{-\frac{a_N^2}{1+\rho_*}\right\}
    \sum_{k=1}^{L_N}
    N(r-1)^k
    \left((k+1)(r-1)^{-k}+N^{-q}\right).
\end{equation}
Since
\begin{equation*}
    \exp\left\{-\frac{a_N^2}{1+\rho_*}\right\}
    =
    N^{-2/(1+\rho_*)}(\log N)^{O(1)},
\end{equation*}
and since $L_N=\lfloor\varepsilon\log N\rfloor$, \eqref{eq:rrg-near-sum-1}
implies
\begin{equation}\label{eq:rrg-near-sum-2}
    T_N^{\mathrm{near}}
    \leq
    C N^{-2/(1+\rho_*)}(\log N)^{O(1)}
    \left(
        N L_N^2
        +
        N^{1-q}(r-1)^{L_N}
    \right).
\end{equation}
The first term on the right-hand side of \eqref{eq:rrg-near-sum-2} tends to zero
because
\begin{equation*}
    1-\frac{2}{1+\rho_*}<0.
\end{equation*}
The second term tends to zero by the second condition in
\eqref{eq:rrg-epsilon-conditions}, since
\begin{equation*}
    1-q+\varepsilon\log(r-1)-\frac{2}{1+\rho_*}
    \leq
    1+\varepsilon\log(r-1)-\frac{2}{1+\rho_*}
    <0.
\end{equation*}
Thus
\begin{equation}\label{eq:rrg-near-vanishes}
    T_N^{\mathrm{near}}\longrightarrow0.
\end{equation}

For far pairs, \cref{lem:far-pair} and \eqref{eq:rrg-diagonal-estimate}
give an exponent $q>0$ such that
\begin{equation}\label{eq:rrg-far-correlation}
    |\rho_{xy}^{(N)}|\leq C N^{-q},
    \qquad d_{G_N}(x,y)>L_N.
\end{equation}
Therefore
\begin{equation}\label{eq:rrg-far-exponential}
    \exp\left\{
        -\frac{a_N^2}{1+|\rho_{xy}^{(N)}|}
    \right\}
    =
    N^{-2+o(1)}
\end{equation}
uniformly over far pairs.  Since there are at most $N^2$ far pairs, we get from
\eqref{eq:rrg-far-correlation} and \eqref{eq:rrg-far-exponential} that
\begin{equation}\label{eq:rrg-far-vanishes}
    T_N^{\mathrm{far}}
    \leq
    C N^2 N^{-q}N^{-2+o(1)}
    =
    N^{-q+o(1)}
    \longrightarrow0.
\end{equation}
Combining \eqref{eq:rrg-comparison-split}, \eqref{eq:rrg-near-vanishes}, and
\eqref{eq:rrg-far-vanishes}, we obtain
\begin{equation}\label{eq:rrg-comparison-verified}
    T_N\longrightarrow0.
\end{equation}

By \cref{thm:comparison}, \eqref{eq:rrg-good-size},
\eqref{eq:rrg-rhostar-bound} and \eqref{eq:rrg-comparison-verified} imply
\begin{equation}\label{eq:rrg-good-process-limit}
    \sum_{x\in W_N}
    \delta_{(\widehat Z_x^{(N)}-a_N)/b_N}
    \Rightarrow
    \PPP(\mathrm{e}^{-t}\dd t),
\end{equation}
jointly with convergence of the corresponding maximum to $H$.

Put
\[
    \widehat Y_x^{(N)}=\frac{\widehat Z_x^{(N)}-a_N}{b_N},
    \qquad
    Y_x^{(N)}=\frac{Z_x^{(N)}-a_N}{b_N},\qquad x\in W_N,
\]
and let $D_N=\max_{x\in W_N}|Y_x^{(N)}-\widehat Y_x^{(N)}|$.
Since every $\widehat Z_x^{(N)}$ is standard Gaussian, a union bound gives
\[
    \PP_{G_N}^{\MM}\left(
       \max_{x\in W_N}|\widehat Z_x^{(N)}|>2a_N\right)
       \leq2N \mathrm{e}^{-2a_N^2}=N^{-3+o(1)}.
\]
Since $b_N=a_N^{-1}$, \eqref{eq:rrg-normalization-error} gives
\[
    D_N\leq\Delta_N a_N
                 \max_{x\in W_N}|\widehat Z_x^{(N)}|
          \longrightarrow0
          \qquad\text{in probability}.
\]
In particular, the two rescaled maxima on $W_N$ differ by at most $D_N$.

For the point processes, fix a continuous compactly supported function
$f$ and choose $K>0$ with $\operatorname{supp}f\subset[-K,K]$.
Write $\omega_f$ for its modulus of continuity. On $\{D_N\leq1\}$,
\[
 \left|\sum_{x\in W_N}f(Y_x^{(N)})
           -\sum_{x\in W_N}f(\widehat Y_x^{(N)})\right|
 \leq\omega_f(D_N)
       \sum_{x\in W_N}\one_{\{\widehat Y_x^{(N)}\in[-K-1,K+1]\}}.
\]
The count on the right is tight by \eqref{eq:rrg-good-process-limit},
because the limiting Poisson process has no atom at either endpoint.
The test-function integrals therefore differ by a quantity tending to
zero in probability, so the common normalisation preserves the joint
limit on $W_N$.

Equation \eqref{eq:rrg-bad-process-negligible} shows that adding the bad
vertices changes no compactly supported point-process integral with
probability tending to one. For the maximum, put
\[
    H_N^{\good}=\max_{x\in W_N}Y_x^{(N)},\qquad
    H_N^{\bad}=\max_{x\in V_N\setminus W_N}
       \frac{\varphi_x^{(N)}/\sigma_{r,\MM}-a_N}{b_N}.
\]
For every fixed $t\in\R$,
\[
 \PP_{G_N}^{\MM}(H_N\ne H_N^{\good})
 \leq\PP_{G_N}^{\MM}(H_N^{\bad}>t)
       +\PP_{G_N}^{\MM}(H_N^{\good}\leq t).
\]
The first term tends to zero by \eqref{eq:rrg-bad-max-negligible}, and
the second tends to $\exp(-\mathrm{e}^{-t})$. Letting $t\to-\infty$ proves that
the full maximum agrees with the good-vertex maximum with probability
tending to one. Thus the full point process and maximum have the joint
limit \eqref{eq:rrg-joint-limit}, which gives
\eqref{eq:rrg-point-process-limit} and \eqref{eq:rrg-gumbel-limit}.

The quenched convergence is uniform over $G_N\in\Omega_N$, since it
holds along every such sequence. Together with
$\PP(G_N\in\Omega_N)\to1$, this yields the annealed statement.
\end{proof}

\section{Growing degrees and the complete-graph limit}
\label{sec:gd}

Let $G_N$ be uniform among the simple $r_N$-regular graphs on
$V_N=[N]$, with degrees satisfying \eqref{eq:gd-admissible}.
We use the normalisations $a_N,b_N,\sigma_N$ from
\eqref{eq:rrg-levels} and \eqref{eq:gd-tree-variance}; the associated
point process and maximum are $\eta_N,H_N$, with limiting pair
$(\eta,H)$. Write $L=I-P$ and $M_G=L_{H_0}^{-2}$, extended by zero
on constants.

{The argument of \cref{sec:fixed} does not extend directly to
diverging degrees. For large $N$, the ball of radius $\varepsilon\log N$
in $\T_{r_N}$ has more than $N$ vertices, so balls of this radius in $G_N$
are not trees, and the decomposition into near and far pairs is not
available. Instead, we use that all correlations tend to zero.
\Cref{lem:gd-covariance} provides three estimates with constants depending
only on the spectral gap: an entrywise bound \eqref{eq:gd-entrywise}, a
bound \eqref{eq:gd-total-covariance} on the sum of all covariances, and a
tree approximation \eqref{eq:gd-uniform-tree} of the variances. The first
two suffice to apply \cref{thm:comparison} to the field standardised at
each vertex (\cref{prop:gd-standardized}), and \cref{lem:gd-gap} shows that
the required spectral gap holds with high probability. To pass to the
common normalisation $\sigma_N$, the standard deviations must differ from $\sigma_N$ by an error of smaller order than
$1/\log N$, outside a negligible set. For
$r_N>(\log N)^2$ this follows from \eqref{eq:gd-entrywise}. For
$r_N\leq(\log N)^2$ we use \eqref{eq:gd-uniform-tree} at a radius of order
$\log\log N$, together with a bound on the number of vertices without a
tree-like neighbourhood of this radius (\cref{lem:gd-local-count}).}

For an $r$-regular graph $G$, let $\bad_\ell(G)$ consist of vertices whose induced
radius-$\ell$ ball is not isomorphic to the corresponding ball in $\T_r$.
Consider a connected simple $r$-regular graph $G$ on $N$ vertices,
and write $P=P_G$. Fix $\gamma$ and an integer $\ell$ subject to
\begin{equation}\label{eq:gd-covariance-assumptions}
    r\geq3,\qquad 0<\gamma\leq1,\qquad
    \lambda_1(I-P)\geq\gamma,\qquad \ell\geq1.
\end{equation}
Here $x,y$ range over the vertices of $G$, and $C,c$ denote positive
constants depending only on $\gamma$,
independently of $G,N,r$, and $\ell$.

{The proof of \eqref{eq:gd-entrywise} conditions on the time of the
second jump of the walk. This separates the contribution $I+2P-3\Pi$ of
the first two steps, whose entries differ from those of $I$ by at most
$3/r$. The remainder is controlled by the spectral gap applied to the
functions $P(x,\cdot)-N^{-1}$, whose squared $\ell^2$-norm equals
$r^{-1}-N^{-1}$. The bound \eqref{eq:gd-total-covariance} follows from
\cref{lem:mixing}, and \eqref{eq:gd-uniform-tree} from the argument of
\cref{lem:local-approximation}, where we now keep track of the dependence
on $r$.}

\begin{lemma}\label{lem:gd-covariance}
For connected simple $r$-regular $G$ satisfying
\eqref{eq:gd-covariance-assumptions}, a suitable choice of $C$ and $c$ gives
\begin{align}
    \max_x|M_G(x,x)-1|+\max_{x\ne y}|M_G(x,y)|
       &\leq C/r,\label{eq:gd-entrywise}\\
    \sum_{x,y}|M_G(x,y)|&\leq CN(\log N)^2,
       \label{eq:gd-total-covariance}\\
    \sup_{x\notin\bad_\ell(G)}|M_G(x,x)-\sigma_{r,\MM}^2|
       &\leq C\bigl(\ell^2/N+\ell^2\mathrm{e}^{-c\ell}\bigr).
       \label{eq:gd-uniform-tree}
\end{align}
\end{lemma}

\begin{proof}
Put $\Pi(x,y)=N^{-1}$ and $p_t=p_t^G$. The second jump time of the
walk has density $s\mathrm{e}^{-s}$. Conditioning on this time, using the
Markov property and $Pp_t=p_tP$, gives
\[
    p_t-\Pi=\mathrm{e}^{-t}(I-\Pi)+t\mathrm{e}^{-t}(P-\Pi)
       +\int_0^t s\mathrm{e}^{-s}P(p_{t-s}-\Pi)P\dd s.
\]
Integrating against $t\dd t$ in \eqref{eq:finite-membrane-heat} yields
\[
    M_G=I+2P-3\Pi+\int_0^\infty(t+2)P(p_t-\Pi)P\dd t.
\]
The exponential mixing in \eqref{eq:finite-kernel-mixing-bound}
justifies the exchange of integrals. By
\eqref{eq:finite-graph-spectral-decomposition},
$\|p_t f\|_2\leq \mathrm{e}^{-\gamma t}\|f\|_2$ for $f\in H_0$.
For $\mu_x(z)=P(x,z)-N^{-1}$, symmetry therefore gives
\[
    |(P(p_t-\Pi)P)(x,y)|
       =|\langle\mu_x,p_t\mu_y\rangle|
       \leq \mathrm{e}^{-\gamma t}(r^{-1}-N^{-1}).
\]
Each entry of the integral is thus bounded in absolute value by
$(\gamma^{-2}+2\gamma^{-1})/r$.
Since $P(x,x)=0$ and $P(x,y)\leq r^{-1}$, this proves
\eqref{eq:gd-entrywise}.

Moreover, \eqref{eq:finite-kernel-mixing-bound} and
$\sum_y p_t(x,y)=1$ give
$\sum_y|p_t(x,y)-N^{-1}|\leq\min\{2,N\mathrm{e}^{-\gamma t}\}$.
Splitting the heat integral at $\gamma^{-1}\log N$, we obtain
\[
    \sum_{x,y}|M_G(x,y)|
       \leq N\int_0^\infty t\min\{2,N\mathrm{e}^{-\gamma t}\}\dd t
       \leq C_\gamma N(\log N)^2.
\]

At $x\notin\bad_\ell(G)$, couple the walks on $G$ and $\T_r$ using the
same holding times and corresponding choices for their first $\ell$ jumps
(see \eqref{eq:local-path-count-identity}). Thus
$|p_t^G(x,x)-p_t^{\T_r}(o,o)|\leq2\PP(\Pois(t)>\ell)$.
For $T=\ell/(2\mathrm{e})$ this is at most $2^{1-\ell}$ on $[0,T]$.
By \eqref{eq:tree-heat-kernel-tail-pointwise},
$p_t^{\T_r}(o,o)\leq \mathrm{e}^{-\kappa_r t}$ with $\kappa_r$ from
\eqref{eq:tree-spectral-radius}.
Using \eqref{eq:finite-membrane-heat} and the decomposition
\eqref{eq:local-approximation-splitting}, we obtain
\[
    |M_G(x,x)-\sigma_{r,\MM}^2|
    \leq T^2 2^{-\ell}+\frac{T^2}{2N}
       +\int_T^\infty t\bigl(\mathrm{e}^{-\gamma t}+\mathrm{e}^{-\kappa_r t}\bigr)\dd t.
\]
Since $\kappa_r\geq1-2\sqrt2/3>0$, this proves
\eqref{eq:gd-uniform-tree} uniformly in $r$.
\end{proof}

Let $(G_N)$ be a deterministic sequence of connected simple $r_N$-regular
graphs on $N$ vertices and fix $\gamma$ such that
\begin{equation}\label{eq:gd-standardized-assumptions}
    r_N\to\infty,\qquad 0<\gamma\leq1,\qquad
    \lambda_1(I-P_{G_N})\geq\gamma.
\end{equation}
Put $s_{N,x}^2=M_{G_N}(x,x)$ and
$X_{N,x}=\varphi_x^{(N)}/s_{N,x}$, and write
\[
    \eta_N^X=\sum_{x\in V_N}\delta_{(X_{N,x}-a_N)/b_N},\qquad
    H_N^X=\frac{\max_{x\in V_N}X_{N,x}-a_N}{b_N}.
\]

{Since all correlations are at most of order $1/r_N$, we may take
$\rho_*=1/2$ in \cref{thm:comparison}. Each pair then contributes at most
$N^{-2+o(1)}$ times its correlation to $T_N$, and
\eqref{eq:gd-total-covariance} shows that $T_N\to0$.}

\begin{proposition}\label{prop:gd-standardized}
For deterministic connected simple $r_N$-regular graphs satisfying
\eqref{eq:gd-standardized-assumptions}, under $\PP_{G_N}^{\MM}$,
\[
    (\eta_N^X,H_N^X)\Longrightarrow(\eta,H).
\]
\end{proposition}

\begin{proof}
By \cref{lem:gd-covariance}, $s_{N,x}^2=1+O_\gamma(r_N^{-1})$
uniformly in $x$, and hence $s_{N,x}^2\geq1/2$ for large $N$.
Writing $\rho_{N,xy}=M_{G_N}(x,y)/(s_{N,x}s_{N,y})$, we obtain
\[
    \delta_N:=\max_{x\ne y}|\rho_{N,xy}|
       \leq C_\gamma/r_N\to0,\qquad
    \sum_{x,y}|\rho_{N,xy}|\leq C_\gamma N(\log N)^2.
\]
We apply \cref{thm:comparison} with $I_N=V_N$, so $m_N=N$. Since
$\delta_N\to0$, we have $\delta_N\leq\rho_*:=1/2$ for large $N$. As
$\mathcal H_N$ is increasing,
\[
    T_N\leq\mathcal H_N(\delta_N)\sum_{x\ne y}|\rho_{N,xy}|
       \leq\frac{C_\gamma N(\log N)^2}{\sqrt{1-\delta_N^2}}
          \exp\left\{-\frac{a_N^2}{1+\delta_N}\right\}
       =N^{-1+o(1)}\longrightarrow0,
\]
because $a_N^2=2\log N+O(\log\log N)$. \Cref{thm:comparison} proves the
assertion.
\end{proof}

Let $G_N$ again be uniform among the simple $r_N$-regular graphs
on $[N]$, with degrees satisfying \eqref{eq:gd-admissible}.

{We next show that the spectral gap of the uniform $r_N$-regular
graph is bounded below by $1/2$ with high probability, for all diverging
degrees. For $r_N\leq N/2$, this follows from bounds of order
$\sqrt{r_N}$ on the nontrivial eigenvalues of the adjacency matrix. For
$r_N>N/2$, we use that the complement of a uniform regular graph is again
a uniform regular graph.}

For a regular graph $G$ on $[N]$, let $A_G$ denote its adjacency matrix and
write $\Lambda(G)=\|A_G|_{\mathbf1^\perp}\|_{\mathrm{op}}$.
Here $C$ denotes a positive absolute constant independent of $N$
and the degree sequence.

\begin{lemma}[{\cite[Theorem~1.1]{CGJ2018};
                \cite[Theorem~A]{TY2019}}]\label{lem:gd-spectral-input}
Under \eqref{eq:gd-admissible} and $r_N\leq N/2$, a suitable choice of $C$ gives
\[
    \PP\bigl(\Lambda(G_N)\leq C\sqrt{r_N}\bigr)
       \longrightarrow1.
\]
\end{lemma}

The first cited theorem gives this bound for $r_N\leq N^{2/3}$.
The second, with its parameter $\alpha=2/3$, gives the same bound for
$N^{2/3}\leq r_N\leq N/2$. A common choice of $C$ gives the bound
throughout $r_N\leq N/2$.

\begin{lemma}\label{lem:gd-gap}
Under \eqref{eq:gd-admissible},
\[
    \PP\left(G_N\text{ is connected and }
       \lambda_1(I-P_{G_N})\geq\frac12\right)\longrightarrow1.
\]
\end{lemma}

\begin{proof}
For $r_N\leq N/2$, \cref{lem:gd-spectral-input} gives
$\Lambda(G_N)=O(\sqrt{r_N})$ with high probability.
Consequently, $\Lambda(G_N)/r_N\to0$ in probability.

If $N/2<r_N\leq3N/4$, the complement $\overline G_N$ is uniform
simple regular of degree $d_N=N-1-r_N\in[N/4-1,N/2)$.
Applying \cref{lem:gd-spectral-input} to $\overline G_N$ and using
$A_{G_N}|_{\mathbf1^\perp}=-I-A_{\overline G_N}|_{\mathbf1^\perp}$,
we obtain
\[
    \frac{\Lambda(G_N)}{r_N}
       \leq\frac{1+\Lambda(\overline G_N)}{r_N}
       =O(N^{-1/2})
\]
with high probability. Finally, if $r_N>3N/4$, the deterministic
bound $\|A_{\overline G_N}\|_{\mathrm{op}}\leq N-1-r_N$ gives
\[
    \sup\operatorname{spec}(P_{G_N}|_{\mathbf1^\perp})
       \leq\frac{N-2-r_N}{r_N}<\frac13.
\]
Thus, in every range, all eigenvalues of $P_{G_N}|_{\mathbf1^\perp}$
are at most $1/2$ with high probability. This excludes disconnectedness
and gives the asserted gap.
\end{proof}

{For $r_N\leq(\log N)^2$, we need the tree approximation
\eqref{eq:gd-uniform-tree} of the variance at all but few vertices. The
next lemma shows that at most $N^{o(1)}$ vertices have a neighbourhood of
radius $A\log\log N$ that is not a tree. We cannot argue as in
\cref{lem:exploration-bad}, since the probability that the configuration
model produces a simple graph is not bounded away from zero when
$r_N\to\infty$. Instead, we explore the uniform simple graph directly and
bound the conditional probability of each edge by a switching argument.}

Let $G_{N,r}$ be uniform among the simple $r$-regular
graphs on $[N]$. Fix $A>0$ and let $r=r_N$ and $\ell=\ell_N$ satisfy
\begin{equation}\label{eq:gd-local-count-assumptions}
    3\leq r\leq(\log N)^2,\qquad Nr\text{ even},\qquad
    \ell=\lceil A\log\log N\rceil.
\end{equation}
Fix $\varepsilon>0$.

\begin{lemma}\label{lem:gd-local-count}
Uniformly over degrees satisfying \eqref{eq:gd-local-count-assumptions},
\begin{equation}\label{eq:gd-polylog-local}
    \E|\bad_\ell(G_{N,r})|
    \leq\exp\{O_A((\log\log N)^2)\}=N^{o(1)}.
\end{equation}
Consequently,
\[
    \PP\bigl(|\bad_\ell(G_{N,r})|>N^\varepsilon\bigr)
    \leq N^{-\varepsilon+o(1)}\longrightarrow0.
\]
\end{lemma}

\begin{proof}
Put $S_j=1+r\sum_{i=0}^{j-1}(r-1)^i$ and $K=rS_\ell$.
Fix a prescribed edge set $F$ with
$m=|F|\leq K$, whose occurrence has positive probability, and an edge
$uv\notin F$.  Among simple regular graphs containing $F$, let
$\mathcal A$ contain those with $uv$ and $\mathcal B$ those without it.
For $G\in\mathcal A$, replace $uv,xy$ by $ux,vy$, where $(x,y)$ is an
oriented edge.  This replacement is allowed if the four vertices are
distinct, $xy\notin F$, and $ux,vy\notin E(G)$.  Of the $Nr$ oriented
edges, at most $2m$ lie in $F$, at most $4r$ touch $u$ or $v$, and at
most $2r^2$ have $x\in N_G(u)$ or $y\in N_G(v)$.  Thus each
$G\in\mathcal A$ allows at least $D_m=Nr-2m-4r-2r^2$ such
replacements into $\mathcal B$.  Conversely, each $G'\in\mathcal B$
can be obtained in at most $r^2$ ways: the choices
$x\in N_{G'}(u)$ and $y\in N_{G'}(v)$ determine the original graph uniquely.
Since $K=\exp\{O_A((\log\log N)^2)\}=N^{o(1)}$, uniformly for
$m\leq K$ we have $D_m\geq Nr/2$ for large $N$. Double-counting yields
\[
    |\mathcal A|D_m\leq|\mathcal B|r^2,
    \qquad
    \PP(uv\in E(G_{N,r})\mid F\subseteq E(G_{N,r}))
    \leq\frac{r^2}{D_m}\leq\frac{2r}{N}.
\]

As in the proof of \cref{lem:exploration-bad}, fix $v$ and explore its
neighbourhood in increasing distance from $v$. At each vertex reveal
its complete neighbour list, including lists at distance $\ell$.
Vertices first discovered at distance $\ell+1$ are not processed.
If $F$ is the set of revealed edges, the conditional graph is uniform
among simple regular graphs containing $F$: all previously processed
vertices already have their $r$ prescribed neighbours, so their complete
lists impose no further restrictions.

At most $S_\ell$ lists are revealed, at most $S_{\ell+1}$ vertices are
discovered, and $|F|\leq K$. At each step, the conditional probability
that a previously unknown edge leads to an already discovered vertex
is therefore at most $2rS_{\ell+1}/N$. If this never happens, the
induced radius-$\ell$ ball is a tree. A union bound gives
\[
    \PP(v\in\bad_\ell(G_{N,r}))
       \leq\frac{2rS_\ell S_{\ell+1}}N.
\]
Summing over $v$ and using
$2rS_\ell S_{\ell+1}=\exp\{O_A((\log\log N)^2)\}$ proves
\eqref{eq:gd-polylog-local}. Markov's inequality proves the last claim.
\end{proof}

{The proof of \cref{thm:gd-main} follows the last steps of the
proof of \cref{thm:rrg-extremes}. We start from \cref{prop:gd-standardized},
remove the vertices at which the tree approximation of the variance is not
available, and replace the individual standard deviations by $\sigma_N$.}

\begin{proof}[Proof of \cref{thm:gd-main}]
Choose $A$ sufficiently large and put $\ell_N=\lceil A\log\log N\rceil$.
Let $W_N=V_N\setminus\bad_{\ell_N}(G_N)$ if $r_N\leq(\log N)^2$,
and $W_N=V_N$ otherwise. By \cref{lem:gd-gap,lem:gd-local-count},
the sets
\begin{equation}\label{eq:gd-good-event}
    \Omega_N=\{G_N:\ G_N\text{ connected},\
       \lambda_1(I-P_{G_N})\geq1/2,\
       |V_N\setminus W_N|\leq N^{1/2}\}
\end{equation}
have probability tending to one. Fix $G_N\in\Omega_N$ and set
$s_{N,x}^2=M_{G_N}(x,x)$, $X_{N,x}=\varphi_x^{(N)}/s_{N,x}$.
By \cref{prop:gd-standardized}, the normalised extremal process and
maximum of $X_N$ converge jointly to $(\eta,H)$.

The estimates \eqref{eq:gd-uniform-tree} and \eqref{eq:gd-entrywise},
respectively, give
\[
    \sup_{x\in W_N}|s_{N,x}^2-\sigma_N^2|
    \leq\begin{cases}
       C(\ell_N^2/N+\ell_N^2\mathrm{e}^{-c\ell_N}),&r_N\leq(\log N)^2,\\
       C/r_N,&r_N>(\log N)^2.
    \end{cases}
\]
For the second bound we used $\sigma_N^2=1+O(r_N^{-1})$.
For $cA>1$,
\begin{equation}\label{eq:gd-normalization-error}
    \Delta_N:=\sup_{x\in W_N}|s_{N,x}/\sigma_N-1|,
    \qquad\Delta_N\log N\longrightarrow0.
\end{equation}
Since $s_{N,x}^2\leq1+C/r_N$, for every fixed $t$ a union bound yields
\[
    \PP_{G_N}^{\MM}\!\left(
       \max_{x\notin W_N}\varphi_x^{(N)}>\sigma_N(a_N+t b_N)\right)
    \leq N^{1/2}\exp\!\left\{
       -\frac{\sigma_N^2(a_N+t b_N)^2}{2(1+C/r_N)}\right\}
    =N^{-1/2+o(1)}.
\]
The probability of $\max_{x\notin W_N}X_{N,x}>a_N+t b_N$
is also at most $N^{-1/2+o(1)}$.
Deleting these vertices therefore preserves both limits; for the maximum,
let $t\to-\infty$ after $N\to\infty$.

For $x\in W_N$, write $Z_{N,x}=(X_{N,x}-a_N)/b_N$ and
$Y_{N,x}=(\varphi_x^{(N)}/\sigma_N-a_N)/b_N$. A Gaussian union bound gives
\[
    \PP_{G_N}^{\MM}\!\left(\max_x|X_{N,x}|>2a_N\right)
       \leq2N \mathrm{e}^{-2a_N^2}=N^{-3+o(1)}.
\]
Consequently, by \eqref{eq:gd-normalization-error},
\[
    \max_{x\in W_N}|Y_{N,x}-Z_{N,x}|
       \leq\Delta_N a_N\max_x|X_{N,x}|\longrightarrow0
       \quad\text{in probability},
\]
so the maxima differ by $o_{\PP}(1)$. For each continuous compactly
supported test function, uniform continuity and tightness of the numbers
of $Z_{N,x}$ in compact intervals show that its two point-process
integrals also differ by $o_{\PP}(1)$. This proves the joint limit.
The annealed conclusion follows from $\PP(G_N\in\Omega_N)\to1$.
\end{proof}

\begin{proof}[Proof of \cref{cor:gd-transition}]
By \eqref{eq:gd-tree-variance}, $\sigma_N=1+3/(2r_N)+O(r_N^{-2})$.
The change of normalisation is $z\mapsto\sigma_N z+c_N$, where
$c_N=(\sigma_N-1)a_N^2\sim3\log N/r_N$.
For finite $\theta$, this map and its inverse converge locally uniformly
to translation by $3\theta$, so \cref{thm:gd-main} applies.
Otherwise, use $\widetilde H_N=\sigma_NH_N+c_N$ and tightness of $H_N$.
\end{proof}

For the complete graph $K_N$, that is, $r_N=N-1$, the identity $L|_{H_0}=N(N-1)^{-1}I$ gives, with independent
standard Gaussian variables $\xi_x$ and $\bar\xi=N^{-1}\sum_x\xi_x$,
\[
    (\varphi_x)_{x=1}^N\overset{\mathrm d}=
       \left(\frac{N-1}{N}(\xi_x-\bar\xi)\right)_{x=1}^N,
    \qquad
    M_{K_N}(x,y)=\left(\frac{N-1}{N}\right)^2
       \left(\delta_{xy}-\frac1N\right).
\]
Thus $M_{K_N}(x,x)=(1-N^{-1})^3\to1$, and \cref{cor:gd-transition}
{with $\theta=0$ in \eqref{eq:gd-transition-assumption}}
yields the joint limit $(\eta,H)$ with normalisation $a_N,b_N$.

\end{document}